\documentclass[11pt,a4paper]{article}
\usepackage[T1]{fontenc}
\usepackage{lmodern,microtype,amsmath,amssymb,amsthm,mathtools}
\usepackage[a4paper,margin=28mm,headheight=14pt,headsep=7mm]{geometry}
\usepackage{fancyhdr,needspace}
\usepackage[hidelinks,bookmarksnumbered=true]{hyperref}
\usepackage{bookmark}
\hypersetup{pdftitle={Sharp bounds for the nesting depth of planar Laplace eigenfunctions},pdfauthor={Hairong Liu, Long Tian, Xiaoping Yang}}
\theoremstyle{plain}
\newtheorem{theorem}{Theorem}[section]
\newtheorem{lemma}[theorem]{Lemma}
\newtheorem{proposition}[theorem]{Proposition}
\newtheorem{corollary}[theorem]{Corollary}
\theoremstyle{definition}
\newtheorem{definition}[theorem]{Definition}
\theoremstyle{remark}

\allowdisplaybreaks[2]
\newcommand{\R}{\mathbb R}

\newcommand{\arxivref}[1]{\href{https://arxiv.org/abs/#1}{arXiv:#1}}
\newcommand{\dist}{\operatorname{dist}}

\newcommand{\U}{\mathcal U}
\newcommand{\subhd}[1]{\par\smallskip\noindent\textbf{#1.}\enspace}
\numberwithin{equation}{section}
\newcommand{\N}{\mathcal N}

\newcommand{\diver}{\operatorname{div}}
\newcommand{\g}{\nabla}

\newcommand{\supp}{\operatorname{supp}}
\newcommand{\D}{\mathbb D}
\newcommand{\Hp}{\mathbb H}
\newcommand{\re}{\operatorname{Re}}
\newcommand{\im}{\operatorname{Im}}

\title{Sharp bounds for the nesting depth of planar Laplace eigenfunctions}
\author{Hairong Liu$^{1}$\qquad Long Tian$^{1}$\qquad Xiaoping Yang$^{2}$}
\date{}
\begin{document}
\maketitle
\thispagestyle{plain}
\begin{center}
\small
$^{1}$ School of Mathematics and Statistics, Nanjing University of Science and Technology\\
\texttt{hrliu@njust.edu.cn}; \texttt{tianlong19850812@163.com}\\[3pt]
$^{2}$ School of Maths, Nanjing University\\
\texttt{xpyang@nju.edu.cn}
\end{center}

\begin{abstract}
The nesting depth of a real Laplace eigenfunction is the largest
number of strictly nested interior nodal Jordan curves. On a fixed
bounded simply connected planar domain, this paper establishes the
bound $C_\Omega\sqrt{\lambda}$ at eigenvalue $\lambda$, and hence
$C'_\Omega\sqrt{k}$ at spectral index $k$, for homogeneous Dirichlet
data on continuous local boundary graphs and for homogeneous Neumann
or constant nonnegative Robin data on Lipschitz boundary graphs.
The constants in the Robin estimate are independent of the Robin
parameter throughout $[0,\infty)$. The argument bounds the number
of intersections along a suitably chosen path from an interior
point to the boundary. For continuous Dirichlet graphs, summability
of physical scales in conformal coordinates replaces a Dini
condition. For Neumann and Robin data, the boundary density is
retained in a weighted estimate, and its favorable sign is used
at the terminal scale. Radial eigenfunctions of the disk establish
optimality of the spectral exponents, uniformly even for sequences
of varying nonnegative Robin parameters.
\end{abstract}


\section{Introduction and main results}\label{intro}
The topology of the zero set of a Laplace eigenfunction records
information not captured by its length or by the number of its
nodal domains. A natural question is how many closed nodal curves
can be arranged one inside another. This paper addresses the
spectral growth of the maximum depth of such an arrangement,
with particular emphasis on the regularity of the boundary and
uniformity with respect to the Robin parameter.

Let $\Omega\subset\R^2$ be a fixed bounded simply connected domain. For a real nonzero solution of $-\Delta u=\lambda u$
in $\Omega$ use its analytic representative and set
$Z(u)=\{z\in\Omega:u(z)=0\}$. \begin{definition}[Strict nesting]\label{def:depth}
The \emph{nesting depth} $d(u)$
is the supremum of the lengths $m$ of families of Jordan curves
$\Gamma_i\subset Z(u)$ whose bounded interiors $G_i$ satisfy
\[
 \overline G_1\subset G_2,\quad\ldots,\quad
 \overline G_{m-1}\subset G_m,\qquad \overline G_m\subset\Omega .
\]
The empty family has length zero. Singular zeros are allowed on
the curves, and a curve may be part of a larger connected nodal
set. Simple connectivity puts the closed interior of every
Jordan curve in $\Omega$ inside $\Omega$, by separation.
We count only interior curves. The outer boundary itself contributes
nothing to the depth.
\end{definition}

A $C^0$ domain here is locally the epigraph $Y>g(X)$ of a
continuous function in a rectangle after a rigid change of coordinates
at each boundary point. For a Lipschitz domain the functions $g$
can be chosen Lipschitz. The $C^0$ assumption places no restriction
on the modulus of continuity beyond continuity itself. In particular,
a continuous local boundary graph is not being identified with an
arbitrary Jordan boundary. No boundary arclength measure is needed
for the Dirichlet part of the result.

\begin{theorem}[Sharp spectral-order bound]\label{main}
Consider either of the following problems, with outward normal $\nu$.
\begin{enumerate}
\item On a $C^0$ domain, impose the homogeneous Dirichlet
condition $u\in H^1_0(\Omega)$.
\item On a Lipschitz domain, impose the homogeneous Neumann
condition $\partial_\nu u=0$ or the homogeneous Robin condition
$\partial_\nu u+\sigma u=0$ with a constant $\sigma>0$.
\end{enumerate}
For every real eigenfunction $u$ at the $k$th eigenvalue
$\lambda=\lambda_k$, counted with multiplicities from $k=1$,
\begin{equation}\label{mainbound}
 d(u)\le C_\Omega\sqrt{\lambda_k}\le C'_\Omega\sqrt{k}.
\end{equation}
On a fixed Lipschitz domain one pair of constants works for all
three problems and all $0\le\sigma<\infty$, with $\sigma=0$
denoting the Neumann case. Both powers $1/2$ are optimal already on
the unit disk, in the sense of the sequences in \eqref{sharp}.
The statement is about the optimal exponent; it does not assert an
optimal value of the domain-dependent constant or a nonzero lower
bound for every eigenfunction.
\end{theorem}

\subsection{The variational problems and the role of the index}
Write $\lambda_k^D$ for the Dirichlet spectrum and
$\lambda_k(\sigma)$ for the Robin spectrum, including
$\lambda_k^N=\lambda_k(0)$. In the first problem
\begin{equation}\label{eq:eigen}
 \int_\Omega \nabla u\cdot\nabla v=\lambda\int_\Omega uv,
 \qquad v\in H^1_0(\Omega).
\end{equation}
In the second problem $u\in H^1(\Omega)$ satisfies
\begin{equation}\label{eq:robin}
 \int_\Omega\nabla u\cdot\nabla v+
 \sigma\int_{\partial\Omega}(\operatorname{Tr}u)(\operatorname{Tr}v)\,ds
 =\lambda\int_\Omega uv,\qquad v\in H^1(\Omega).
\end{equation}
Here $ds$ is arclength. Traces are implicit below. The forms
are closed and nonnegative. Compactness follows by zero extension
to an enclosing square for the Dirichlet space and by the compact
Sobolev embedding on a bounded Lipschitz domain for the second
problem. In particular $\lambda_1^N=0$ corresponds to constants
and is consistent with \eqref{mainbound}.

Let $V_k$ be an eigenspace at a listed eigenvalue. The estimate
holds for $\sup_{0\ne u\in V_k}d(u)$ over real modes, including
the first occurrence of a multiple eigenvalue. For the index
estimate, take an interior square of side $a$. Its Dirichlet
modes with both indices at most $\lceil\sqrt{k}\rceil$ span a
space of dimension at least $k$ after zero extension. Their
boundary penalty vanishes, so in every case
\begin{equation}\label{sqindex}
 \lambda_k\le 2\pi^2 a^{-2}\lceil\sqrt{k}\rceil^2 .
\end{equation}
No eigenvalue asymptotics for a rough domain are required.

\subsection{A spectral-topological bound}
For comparison, a bound of order $k$ holds without the quantitative
boundary estimates developed in this paper. The following elementary
argument isolates exactly where the improvement to the order $\sqrt{k}$
is needed. Write $|E|$ for planar Lebesgue measure.

\begin{proposition}[Spectral and area bounds]\label{prop:courant}
For the Dirichlet problem on any bounded planar domain with compact
Dirichlet resolvent, and for the Neumann or nonnegative constant
Robin problem on any bounded Lipschitz domain, every family counted
by Definition~\ref{def:depth} satisfies
\begin{equation}\label{eq:courant-area}
 d(u)\le k-1,\qquad
 d(u)\,\pi j_{0,1}^2\le \lambda_k |\Omega|.
\end{equation}
In the Dirichlet case the second inequality strengthens to
$(d(u)+1)\pi j_{0,1}^2\le\lambda_k |\Omega|$.
Here the closed interiors of the curves are required to lie in
$\Omega$, as in Definition~\ref{def:depth}; the domain is connected.
\end{proposition}
\begin{proof}
Let $m$ be the length of any strictly nested family. Partition $\Omega$
up to its interfaces into $E_1=G_1$, $E_i=G_i\setminus\overline G_{i-1}$
for $2\le i\le m$, and $E_{m+1}=\Omega\setminus\overline G_m$.
They are nonempty open sets. For $m=0$ use only $E_1=\Omega$.
Let $u_i$ denote the restriction of $u$ to $E_i$, extended by zero.
These functions belong to the form domain and have disjoint supports
up to sets of measure zero. Here are the details of the restriction.
For $\epsilon>0$, the truncation
$T_\epsilon(u)=\operatorname{sgn}(u)(|u|-\epsilon)_+$ vanishes in a
neighborhood of each compact interface, since $u$ is continuous in
$\Omega$ and zero on the interface. Multiply it by a smooth cutoff
that agrees with the indicator of $E_i$ outside this neighborhood.
The resulting function is the zero extension of the truncated
restriction. It belongs to $H^1(\Omega)$, and to $H^1_0(\Omega)$
when $u$ does. On each $E_i$ its gradient is that of the truncation,
which converges in $L^2$ to $\nabla u$ restricted to $E_i$.
The zero extensions converge in $H^1(\Omega)$. On interior layers
$E_i$, $i\le m$, the approximants have compact support in $E_i$;
thus $u|_{E_i}\in H^1_0(E_i)$. For the exterior layer in the
Dirichlet case the same conclusion follows by approximating the
truncated function in $H^1_0(\Omega)$ and multiplying by the fixed
interface cutoff before sending $\epsilon$ to zero. Interior
analyticity ensures that each $u_i$ is nonzero. The interfaces
have planar measure zero by interior analyticity of $u$.

Testing the eigenfunction equation with $u_i$ and using disjoint
supports shows that the quadratic form on the span of these functions
is $\lambda_k$ times the squared $L^2$ norm (also for the boundary
term, since only the exterior layer can meet $\partial\Omega$).
If $m\ge k$, a nonzero linear combination of the first $m$ functions
can be chosen orthogonal to the first $k-1$ eigenfunctions of a
complete orthonormal eigenbasis. Its Rayleigh quotient is $\lambda_k$.
The spectral expansion then puts the combination in the eigenspace
at $\lambda_k$, even when this eigenvalue is multiple. It vanishes
on the nonempty exterior open set, contradicting unique continuation.
Thus $m\le k-1$. This is the variational argument underlying
Courant's theorem; see \cite{CourantHilbert,GHLS}.

For every interior layer the Rayleigh principle and the Faber--Krahn
inequality \cite{Henrot} give
\[
 \lambda_k\ge\lambda_1^D(E_i)\ge\frac{\pi j_{0,1}^2}{|E_i|}.
\]
Sum over $i\le m$, or over all $m+1$ layers for Dirichlet data.
These bounds hold for every $m$, and hence for $d(u)$, which is finite.
\end{proof}

\subsection{A path to the boundary}
Put $K=1+\sqrt\lambda$ and $\delta(z)=\dist(z,\partial\Omega)$.
An exit path from $z$ is a continuous map $\gamma:[0,1]\to
\overline\Omega$ with $\gamma(0)=z$, $\gamma([0,1))\subset\Omega$
and $\gamma(1)\in\partial\Omega$. Its cost is
$\#(\gamma([0,1))\cap Z(u))$, counting distinct interior points.

\begin{theorem}[Exit paths]\label{depth}
Under the hypotheses of Theorem~\ref{main} the following bounds hold.
\begin{enumerate}
\item For the Dirichlet problem every $z\in\Omega$ admits an
exit path of cost at most $C_\Omega K$.
\item For the Neumann and Robin problems fix $c>0$. Every
$z\in\Omega$ with $\delta(z)\ge c/K$ admits an exit path
of cost at most $C_{\Omega,c}K$, uniformly for $0\le\sigma<\infty$.
\end{enumerate}
\end{theorem}

\begin{proof}[Deduction of the upper bounds in Theorem~\ref{main}]
Suppose $m\ge1$. The function $u$ restricted to $G_1$ and extended
by zero belongs to $H^1_0(\Omega)$. Indeed the restrictions of
$\operatorname{sgn}(u)(|u|-\epsilon)_+$ are supported away from
$\partial G_1$ and converge in $H^1(G_1)$ by dominated convergence.
Call the extension $v$. It is nonzero by interior uniqueness.
Testing either variational equation with $v$ gives
\[
 \int_\Omega|\nabla v|^2=\lambda\int_\Omega v^2,\qquad
 \lambda\ge\lambda_1^D(\Omega)>0.
\]
On every simply connected planar domain, the planar Hardy inequality
(Ancona \cite{Ancona}) states that
\begin{equation}\label{hardyinside}
 \int_\Omega v^2/\delta^2\le16\int_\Omega|\nabla v|^2,
 \qquad v\in H^1_0(\Omega).
\end{equation}
For a Riemann map $f:\D\to\Omega$ the Koebe quarter theorem after
a disk automorphism gives $\delta(f(z))\ge(1-|z|^2)|f'(z)|/4$.
In $\D$ integrate $\diver(z/(1-|z|^2))=2/(1-|z|^2)^2$
against the square of a test function $w$. Cauchy--Schwarz yields
$\int w^2/(1-|z|^2)^2\le\int|\nabla w|^2$. Apply the change of
variables, conformal invariance of the energy and density.

Consequently some point in $G_1$ satisfies $\delta(z)\ge 1/(5K)$.
Every exit path from that point crosses the $m$ curves at distinct
interior zeros. Theorem~\ref{depth} bounds $m$ by $C_\Omega K$.
The positive lower bound on $\lambda$ absorbs the additive one,
independently of $\sigma$. Now apply \eqref{sqindex}.
\end{proof}

\subsection{Sharpness uniformly along the Robin family}
On the unit disk, let $j_{0,q}$ be the $q$th positive zero of
$J_0$. For every $q\ge1$ choose any constant $\sigma_q\ge0$.
There is exactly one $t_q\in(j_{0,q},j_{0,q+1})$ satisfying
\[
             t_q J_0'(t_q)+\sigma_q J_0(t_q)=0.
\]
Indeed $R(t)=-tJ_0'(t)/J_0(t)$ increases from $-\infty$ to
$+\infty$ on that interval since $R'=t+R^2/t$ and the zeros
are simple. For Dirichlet data take $t_q=j_{0,q+1}$.
The mode $u_q(z)=J_0(t_q|z|)$ has exactly $q$ interior circles and
$t_q/(\pi q)\to1$ uniformly by the Bessel asymptotics \cite{DLMF}.
The min--max principle implies
$\lambda_k^N\le\lambda_k(\sigma)\le\lambda_k^D$.
By the Dirichlet and Neumann Weyl laws on the disk
\cite[Theorem~12.1]{Laug}, $\lambda_k^N\sim4k$ and
$\lambda_k^D\sim4k$. Thus for any index $k_q$ of $t_q^2$,
\begin{equation}\label{sharp}
 \lim_{q\to\infty}\frac{d(u_q)}{t_q}=\frac1\pi,\qquad
 \lim_{q\to\infty}\frac{d(u_q)}{\sqrt{k_q}}=\frac2\pi .
\end{equation}
Here $k_q\to\infty$ by \eqref{sqindex}. This proves sharpness
even if the choice among the three problems varies with $q$.

\begin{corollary}[Maximum up to a given index]\label{envelope}
Let $\mathcal B$ stand for a Dirichlet, Neumann or nonnegative
constant Robin boundary condition, and define
\[
 \mathfrak D_{\mathcal B}(\Omega,N)
 =\sup\{d(u):0\ne u\text{ is a real eigenfunction at }
          \lambda_j^{\mathcal B},\ 1\le j\le N\}.
\]
In the setting of Theorem~\ref{main},
$\mathfrak D_{\mathcal B}(\Omega,N)\le C_\Omega\sqrt N$.
On the unit disk,
\[
 \liminf_{N\to\infty}\ \inf_{\mathcal B}
 \frac{\mathfrak D_{\mathcal B}(\D,N)}{\sqrt N}
 \ \ge\ \frac2\pi .
\]
\end{corollary}
\begin{proof}
The upper bound follows from \eqref{mainbound}. Fix $0<b<2/\pi$
and put $q=\lfloor b\sqrt N\rfloor$. The uniform limit
\eqref{sharp} gives $k_q/N\to\pi^2 b^2/4<1$ uniformly in
$\mathcal B$. Thus every such problem on the disk has a mode of
index at most $N$ with $q$ nested circles for all sufficiently
large $N$. Let $b$ increase to $2/\pi$.
\end{proof}
This lower bound concerns the maximum over an initial spectral
interval. For example, angular modes on the disk with their first radial
factor have zero depth. The optimal numerical constant in the
upper estimate remains undetermined.

\subsection{Context and structure of the proof}
Canzani and Sarnak \cite{CS} studied the topology and nesting
configurations of monochromatic random waves. Koirala \cite{Koi} studied nested loops for sums of
eigenfunctions on closed surfaces. Our question concerns the longest
chain for an individual eigenfunction in a bounded domain. Total
nodal-domain counts, including those considered for the Robin
problem by Gittins, Hassannezhad, L\'ena and Sher \cite{GHLS}, give
a different statistic. Many domains can occur side by side without
contributing to a single chain.

Sharp upper bounds for nodal measure under Dirichlet conditions
on $C^1$ and quasiconvex Lipschitz domains were obtained in
\cite{Area,ZZ}. For the Neumann problem see \cite{CY,CZZ}
and for uniform Robin nodal measure estimates on $C^{1,1}$ domains
see \cite{LTY}. These results concern geometric measure, not the largest nested
family. A perimeter bound combined with Faber--Krahn for the
innermost region alone would lose a factor of order $\sqrt{\lambda}$.
The key additional ingredient here is to select a path to the boundary
and bound its number of distinct zeros. Proposition~\ref{prop:courant}
serves as a baseline which needs no such path estimate.

The common argument in Section~\ref{paths} chooses interior
points at successively smaller conformal scales. At each step
a propagation estimate selects the next center. A comparison
between scales then contracts a logarithmic growth ratio.
The essential issue is to make the sum of the errors at most
$C_\Omega K$. For continuous Dirichlet graphs, the interior
lengths $s|F'(x+is/2)|$ of a conformal chart $F$ are summable
along the chosen centers. Their summability survives even when
the graph has no Dini modulus. Sections~\ref{fields}--\ref{comparison}
use the same exponential weight at every scale in a chart and
finish the path by planar quasiconformal factorization.

For the Lipschitz problems the scale errors have geometric decay.
The issue is the factor $\sigma |F'_b|$ in the boundary integral,
where $F'_b$ is a boundary derivative. Sections~\ref{init}
and \ref{rpath} derive the exit result from a weighted estimate
and a comparison argument at the final scale. Sections~\ref{sec:half}
and \ref{phase} prove the estimate with the whole positive
boundary term in the operator. Appendix~\ref{sec:gaugesolve}
supplies the common first-order correction for the two weights.
All constants below may change from line to line. Dependence on a
subdivision parameter is indicated explicitly where it matters.

\section{From local growth to crossings of nodal curves}\label{paths}
This section develops the part of the construction common to all
three boundary conditions. The propagation and counting estimates in this section
concern the equation in the interior. We identify the plane with
$\mathbb C$, put $\Hp=\{z=x+iy:y>0\}$ and use $B_s^+(x)=B_s(x)\cap\Hp$
for real $x$. Centers at zero are sometimes suppressed.
We write $dA=dx\,dy$, $\partial=(\partial_x-i\partial_y)/2$ and
$\bar\partial=(\partial_x+i\partial_y)/2$.

\subsection{The harmonic lift and short paths}
Use $B_s$ in dimension $n=2$ and $\mathbb B_s$ in dimension $n+1$. Set
\[
 \U=\Omega\times\R,\quad U(x,t)=u(x)e^{\sqrt\lambda\, t},\quad
 I_x(s)=\int_{\mathbb B_s((x,0))\cap\U}U^2,\quad
 \N_x(s)=\log\frac{I_x(2s)}{I_x(s)} .
\]
The lift $U$ is harmonic. For the Dirichlet problem it has zero lateral data in the energy sense. Its index is
independent of the height of the center. On interior balls, $\log I_x(s)$
is convex in $\log s$ by the harmonic expansion. The same notation
will be used for local solutions and odd reflections.

\begin{lemma}[Short segments]\label{segments}
Suppose a real solution $v$ of $\Delta v+\mu v=0$, $\mu\ge0$,
is defined on $B_R(a)$ and $R\sqrt\mu\le C_0 N$ with $N\ge1$.
There exists a small dimensional $\beta>0$ such that if
\[
       \sup_{B_R(a)}|v|\le e^{C_0 N}\sup_{B_{\beta R}(a)}|v|<\infty
\]
and $v$ is nonzero, any two points of $B_{\beta R}(a)$ can be
joined in its closure by two line segments meeting at most $C N$
zeros, with $C$ depending only on $n$ and $C_0$. If $v$ is odd across a plane through $a$, any point
of $B_{\beta R}(a)$ off that plane can be joined to $a$ on its own side
up to the endpoint.
\end{lemma}
\begin{proof}
Use a maximizer $b$ on $\overline B_{\beta R}(a)$ as the intermediate
point. In each real unit direction $e$ the function
$\zeta\mapsto v(b+\zeta e)$ extends holomorphically to $|\zeta|<cR$,
with modulus bounded by $C e^{R\sqrt\mu}\sup_{B_R(a)}|v|$.
Indeed apply the $(n+1)$-dimensional Poisson formula to
$v(z)e^{\sqrt\mu t}$ on the sphere centered at $(b,0)$ of radius
$R/2$. For a sphere vector $(\xi',\xi_{n+1})$ the complexified squared
distance $R^2/4-2\zeta e\cdot\xi'+\zeta^2$ has real part at least
$R^2/8$ for sufficiently small $c$. Thus the kernel is bounded
by $C_n/R^n$. Take $8\beta<c$. Jensen's formula centered at the
nonzero value $v(b)$ gives the bound in $|\zeta|\le2\beta R$.
A zero-length segment at $b$ can be discarded. In the odd case choose
the nonzero maximizer on the prescribed side by symmetry and use
convexity of the half-ball.
\end{proof}

\subsection{Periodic graph coordinates}
Take a finite cover by smaller graph patches. Extend each graph continuously to a periodic
function $g$ by interpolation away from a smaller patch. Take the patches small enough that the extension can have
period $2\pi$. Let $F:\Hp\to\{Y>g(X)\}$ be a
periodic conformal chart, $\Hp=\{\im\zeta>0\}$,
$F(\zeta+2\pi)=F(\zeta)+2\pi$.
Let $f$ map the unit disk $\D$ onto the star-shaped
Jordan domain $\{r e^{i\theta}:0\le r<e^{-g(\theta)}\}$, with
$f(0)=0$, $f'(0)>0$. Set
\[
 F(\zeta)=\zeta-i\log\frac{f(e^{i\zeta})}{e^{i\zeta}},
 \qquad \re F'(\zeta)>0 .
\]
Use the logarithm real at the disk origin. The exponential covering
identifies this lift with the required conformal bijection. The real
part assertion is the starlike criterion for $w f'(w)/f(w)$
\cite{Duren}. Indeed Schwarz's lemma applied to
$f^{-1}(e^{-s}f(w))$ and differentiation at $s=0$ gives the sign,
with strict positivity by the minimum principle.
The Jordan boundary extension theorem \cite{Pom} shows that $F$
extends homeomorphically on the real line.

For $0<e<e_0$ the shifted maps $F_e(\zeta)=F(\zeta+i e)$ have smooth
graph boundaries and $\re F_e'>0$ there. Their derivatives are
bounded for each fixed $e$ by periodicity and the expansion at
infinity. We require no uniform derivative bound on the line.
We will translate and dilate these charts. In any fixed rescaling
the shifted maps converge uniformly to the original map on compact
closed half-disks as $e\downarrow0$.

\subsection{Summability of the interior scales}
In a graph chart write $p(x,s)=x+is/2$, $d(x,s)=s|F'(p(x,s))|$
and $Y=\im F$. The Schwarz--Pick lemma for $F'$ between the
upper and right half-planes gives
\begin{equation}\label{sp}
 y|F''(x+iy)|\le\re F'(x+iy)=\partial_y Y(x+iy).
\end{equation}
In particular $y\mapsto y|F'(x+iy)|$ is nondecreasing, since
its derivative is at least $|F'|-y|F''|\ge0$. At a fixed height
the logarithm of $|F'|$ varies by at most the horizontal distance
divided by the height.

\begin{lemma}[Lengths along a descending path]\label{lengths}
Fix an upper bound on $s_0$ in a periodic chart. Suppose that
$s_j=s_0 M^{-j}$, $M\ge2$, and
$|x_{j+1}-x_j|\le s_j/4$ for $0\le j<n$. Then
\begin{equation}\label{dsum}
 \sum_{j=0}^n d(x_j,s_j)\le C_\Omega .
\end{equation}
The constant is independent of the number of steps, the centers, $M$ and
the starting scale.
\end{lemma}
\begin{proof}
Set $x_*=x_n$ and $t_j=s_j/2$. Since $|x_j-x_*|\le s_j/2$,
\eqref{sp} gives $|F'(p(x_j,s_j))|\le e|F'(x_*+it_j)|$.
Write $D_*(y)=F'(x_*+iy)$. Integrating \eqref{sp} down the
vertical line yields
\[
 |D_*(t_j)|\le |D_*(t_0)|+
            \int_{t_j}^{t_0}\frac{\re D_*(v)}v\,dv .
\]
Multiply by $t_j$ and sum. Using
$\sum_{j:t_j\le v}t_j\le2v$ gives
\begin{align*}
 \sum_{j=0}^n t_j |D_*(t_j)|
 &\le 2t_0|D_*(t_0)|+2\int_0^{t_0}\re D_*(v)\,dv\\
 &=2t_0|D_*(t_0)|+2\big(Y(x_*+it_0)-Y(x_*)\big).
\end{align*}
The first term is bounded by Cauchy's estimate on a disk of
radius $t_0/2$ and the second by continuity and periodicity of
$F(z)-z$ on a closed strip. This proves \eqref{dsum}.
\end{proof}

For example, taking $x_j=x$ for every $j$ and $M=2$ gives
$\sum_{j\ge0} 2^{-j}t |F\mkern1mu'(x+i2^{-j}t)|\le C_\Omega$
uniformly for bounded $t>0$. This is a bound on derivatives evaluated
at interior points. It does not bound the sum of the diameters of
the images of the full half-disks. We shall use
this particular case to initialize a comparison with an arbitrarily small
pole height. For a single step between scales with fixed ratio,
the shorter sum in \eqref{eq:holosum} below is sufficient.

\subsection{Propagation with an exponent independent of subdivision}
\begin{lemma}[Propagation to a horizontal interval]\label{lem:horizontal}
Let $B_s^+(x)$ be an upper half-disk with $x\in\mathbb R$, let $F$
be conformal there and let $W=u\circ F$, where
$(\Delta+\lambda)u=0$ on its image, $\lambda\ge0$. Put
\[
 E_M=\{z: |z|\le 3/4,\ \im z\ge 1/(4M)\},\quad
 H\ge\sup_{z\in E_M}|W(x+sz)| ,
\]
where $M\ge8$. Use the unweighted quantities
\[
 \widehat m(x,s)=\sup_{B_{s/64}(x+is/2)}|W|,\quad
 d=s|F'(x+is/2)|.
\]
Assume $W\not\equiv0$ and $0<H<\infty$. For $I=[1/8,1/4]$ or
$I=[-1/4,-1/8]$ there exists $x'\in x+sI$ with
\begin{equation}\label{eq:horizontal}
 \log\frac{H}{\widehat m(x',s/M)}
 \le C\log\frac{H}{\widehat m(x,s)}+C_M(1+\sqrt\lambda\,d).
\end{equation}
The coefficient $C$ is absolute.
\end{lemma}

\begin{proof}
Write $V(z)=W(x+sz)/H$ and
$G(z)=(F(x+sz)-F(x+is/2))/d$. Then
\[
 (\Delta+\mu^2 a)V=0,\qquad \mu=\sqrt\lambda\,d,\qquad
 a=|G'|^2,\qquad |G'(i/2)|=1.
\]
Here $\mu$ is a local frequency for this lemma only. On compact subsets of $B_1^+(0)$ the distortion theorem and Cauchy
estimates give uniform bounds on $a$, $1/a$ and $|\nabla a|$.

Let $b$ be the midpoint of $I$, $t=1/(2M)$ and
$E=\max_{y\in I}\widehat m(x+sy,s/M)/H$. The maximum exists by continuity.
The rectangle below and the disks defining $E$ have neighborhoods inside $E_M$. On the rectangle $P=I\times[t,3/8]$, with $z=\xi+i\eta$, take
\[
 h=e^{-8\pi(\eta-t)}\cos(8\pi(\xi-b)),\qquad
 \phi=h+h^2/2 .
\]
Here $0\le h\le1$, $\Delta h=0$ and
$|\nabla h|=8\pi e^{-8\pi(\eta-t)}$. In particular
$|\nabla\phi|$ and $\Delta\phi$ have absolute positive lower bounds.
An interior weighted estimate on this rectangle gives
\[
 \tau^3\int_P e^{2\tau\phi}|v|^2
 \le C\int_P e^{2\tau\phi}|(\Delta+\mu^2a)v|^2,
 \qquad v\in C_c^\infty(P^\circ),\quad \tau\ge C_M(1+\mu).
\]
For clarity put $P_0=\nabla\phi$, $B=|P_0|^2$, $n=P_0/\sqrt B$,
$X=P_0/B$ and $f=e^{\tau\phi}v$. Set
$S f=\Delta f+(\tau^2 B+\mu^2 a)f$ and $T f=-2\tau P_0\cdot\nabla f$.
Using $DX+DX^{\mathsf T}-(\diver X)I
=(\Delta\phi/B)(I-2n\otimes n)$, verified in the frame
$n,n^\perp$, integration by parts gives
\begin{align*}
 2\int B^{-1}Sf\,Tf&=2\tau\int\frac{\Delta\phi}{B}
       (|\nabla f|^2-2|n\cdot\nabla f|^2)\\
 &\quad+2\tau^3\int\Delta\phi\, f^2+2\tau\mu^2\int\diver(aX)f^2 .
\end{align*}
The negative derivative term is absorbed by $B^{-1}|Tf|^2$.
The potential term and the squared remainder $\tau^2(\Delta\phi)^2 f^2$
are absorbed by the mass for the stated threshold, since $B$ and
$\Delta\phi$ have absolute positive lower bounds and
$|\diver(aX)|\le C_M$.

On $D=B_{1/256}(b+i/8)$ we have $\phi\ge h\ge e^{-33\pi/32}\cos(\pi/32)>1/40$. On sufficiently
thin fixed strips next to the top and vertical sides we have
$\phi\le1/80$, uniformly in $M$. Use $v=\chi V$ with a product
cutoff equal to one on $D$, supported in $P^\circ$, changing only
on these three strips and where $0<\eta-t<1/(128M)$.
The lower transition lies at positive distance, depending only on
$M$, from the complement of the union of the disks defining $E$.
Caccioppoli bounds the unweighted squared commutator integral there
by $C_M(1+\mu^2)E^2$. On the other strips the same bound holds
with $1$ in place of $E$, using $|V|\le1$. Since $\phi\le 3/2$,
\[
 \|V\|_{L^2(D)}\le C_M(1+\mu)
      \big(e^{-\tau/80}+e^{2\tau}E\big).
\]
Taking $\tau=C_M(1+\mu)+\tfrac14\log(1/E)$ with the first
constant sufficiently large gives
$\|V\|_{L^2(D)}\le e^{C_M(1+\mu)} E^{1/320}$.

For clarity, the transfer from $D$ to $B_{1/64}(i/2)$ has an
absolute exponent. Join their centers by a segment in the interior of $E_8$, with a fixed neighborhood containing both disks.
On this subset $|G'|$ is bounded above and below by absolute
constants. By Koebe's theorem the image of the segment has bounded
length and uniformly positive distance from the boundary, and $G(D)$ contains a
fixed-radius disk about its image center. The same bounds hold
for segments from $i/2$ to any point of $B_{1/64}(i/2)$.
Apply the three-ball inequality to the harmonic function
$(V\circ G^{-1})(w)e^{\mu r}$ in $(w,r)\in G(B_1^+(0))\times\mathbb R$.
Use a bounded number of equal-radius balls centered at height zero
along these image paths, with consecutive centers less than one
radius apart. Choose the radius small enough that the first ball
projects into $G(D)$ and all fourfold balls project inside $G(E_8)$.
The initial $L^2$ norm is at most $C e^{C\mu}\|V\|_{L^2(D)}$
by change of variables. Each fourfold norm is at most $Ce^{C\mu}$.
Logarithmic convexity at radii in ratio $1:2:4$ and the final
mean-value estimate give, for an absolute $\gamma>0$,
\[
 \widehat m(x,s)/H\le e^{C(1+\mu)}\|V\|_{L^2(D)}^\gamma.
\]
Combining the bounds and choosing a maximizing $y$ proves
\eqref{eq:horizontal} with $x'=x+sy$.
\end{proof}

\subsection{Choosing centers and counting interior crossings}
Let $s_j=s_0 M^{-j}$, $M\ge8$, $|x_{j+1}-x_j|\le s_j/4$,
$p_j=x_j+is_j/2$, $z_j=F(p_j)$ and $\delta_j=s_j|F'(p_j)|$.
Use chart patches with enough room for all such shifts, possible
since the total displacement is less than $s_0/2$. Denote the
unweighted supremum in Lemma~\ref{lem:horizontal} by
$\widehat m_j=\widehat m(x_j,s_j)$. The quantities $H_j\ge m_j>0$
below will be defined separately for each boundary condition.

\begin{lemma}[Contraction of growth ratios]\label{shrink}
Let $N_j=\log(H_j/m_j)$ and let $b_j\ge1$. Suppose that, for
all sufficiently large $M$, at each nonterminal step a next center
can be chosen so that
\begin{align}
 L_j&=\max\{0,\log(H_j/m_{j+1})\}\le C_1N_j+C_M b_j,\label{startstep}\\
 H_{j+1}&\le C_3\left(e^{C_2\tau}m_{j+1}
                  +e^{-c_2\tau\log M}H_j\right)
       \qquad(\tau\ge C_M b_j).\label{boundstep}
\end{align}
Suppose $C_1,C_2,C_3,c_2$ are positive and independent of $M$.
Then one can fix $M$ so that
\begin{equation}\label{eq:recurrence}
 N_{j+1}\le \tfrac12 N_j+C'_M b_j,\qquad
 \sum_{j=0}^J N_j\le 2N_0+2C'_M\sum_{j<J} b_j .
\end{equation}
\end{lemma}
\begin{proof}
Take $\tau=C_M b_j+L_j/(c_2\log M)$. The second term in
parentheses in \eqref{boundstep} is at most $m_{j+1}$. After
taking logarithms the coefficient of $N_j$ is bounded by
$C_1 C_2/(c_2\log M)$. Fix $M$ to make this at most $1/2$
and then sum. The size of the additive constant plays no role
in the choice of $M$.
\end{proof}

\begin{lemma}[Interior steps]\label{commoncost}
Suppose that for each compact $E\subset B_1^+(0)$ the supremum
of $|u(F(x_j+s_jz))|$ on $E$ has an upper bound $H_j^{\rm int}$
with
\[
 \log(H_j^{\rm int}/\widehat m_j)\le C_{M,E}(1+N_j+K\delta_j).
\]
For fixed sufficiently small $\beta>0$ the points $z_0,z_J$
can be joined by interior steps, each with both endpoints in
$B_{\beta R}(a)$ for some $B_R(a)\Subset\Omega$, with
\begin{equation}\label{eq:stepcost}
 \sum_{\rm steps}\left(1+KR+
    \log\frac{\sup_{B_R(a)}|u|}{\sup_{B_{\beta R}(a)}|u|}\right)
 \le C_{M,\beta}\sum_{j<J}(1+N_j+K\delta_j).
\end{equation}
When $J\ge1$ the right side, up to a constant, also bounds
the number of zeros on a path from $z_0$ to $z_J$. When $J=0$ a
constant path costs at most one.
\end{lemma}
\begin{proof}
For $j<J$, join $p_j$ to $p_{j+1}$ in conformal coordinates
by a segment. Include an auxiliary segment from $p_j$ to a
maximizer of $\widehat m_j$ in its closed disk. After rescaling,
both segments lie in a compact subset of $B_1^+(0)$ depending
only on $M$. Take a slightly larger compact neighborhood still
inside this open half-disk. By Koebe distortion and the quarter
theorem the two image segments have total length at most
$C_M\delta_j$ and their points have distance at least
$c_M\delta_j$ from the complement of the larger image.
Use the assumed bound on the closure of that larger neighborhood.
In particular $|u|\le H^{\rm int}_j$ on all the disks below.
Take $R=c_M\delta_j/8$, $r=\beta R/2$. Starting at the physical
maximizer, take points on the images at arc length steps at most
$r$, including $z_j$ and $z_{j+1}$. At most $C_{M,\beta}$ steps
suffice. For the lift masses $I_a$ of Section~\ref{paths} we have
$I_a(r)\ge c r^3\widehat m_j^2$ at the initial point by the
mean-value inequality, and throughout
$I_a(4r)\le C r^3 e^{8Kr}(H^{\rm int}_j)^2$.
For consecutive points $a,a'$ inclusion and log-convexity give
\[
 I_{a'}(r)\ge I_{a'}(2r)^2/I_{a'}(4r)
            \ge I_a(r)^2/I_{a'}(4r).
\]
Iteration and the bound for $\log(H^{\rm int}_j/\widehat m_j)$
give
\[
 I_a(r)\ge r^3(H^{\rm int}_j)^2
              \exp[-C_{M,\beta}(1+N_j+K\delta_j)] .
\]
Since $I_a(r)\le C r^3 e^{2Kr}\sup_{B_r(a)}|u|^2$, each step
from $z_j$ to $z_{j+1}$ has the required geometry and costs at
most $C_{M,\beta}(1+N_j+K\delta_j)$. The auxiliary segment is used
only for the estimates. Sum and apply Lemma~\ref{segments} to each step.
\end{proof}

\section{Dirichlet data on continuous graphs}\label{fields}
In Sections~\ref{fields}--\ref{comparison} we work with
\eqref{eq:eigen} and normalize $\|u\|_{L^2(\Omega)}=1$.
The growth ratio must be initialized even when the starting
point has very small distance to a continuous boundary. Write
$M_z(s)=\sup_{B_s(z)}|u|$ on interior disks.
A preliminary estimate, proved in Section~\ref{comparison}, is the following.
\begin{proposition}[Interior growth]\label{grow}
If the local boundary graphs are continuous, there exist $c,C>0$
depending on $\Omega$ such that
\[
 \log\frac{M_z(2s)}{M_z(s)}\le CK,\qquad
 z\in\Omega,\qquad 0<s\le c\delta(z).
\]
\end{proposition}

\subsection{A collar for continuous boundary graphs}
To establish a quantitative interior mass bound, we construct a smooth
function on an open neighborhood of the boundary. An admissible
direction on a patch means a constant unit vector $v$ along which
the patch is a graph with the positive direction pointing into the
domain. Short positive translations in this direction preserve
membership in $\Omega$ locally.

\begin{lemma}[A function on a collar]\label{collar}
There is a smooth real function $\psi$ near $\partial\Omega$ with
$|\g\psi|\ge c>0$. Locally its gradient is a nonnegative smooth
linear combination of finitely many admissible directions on that
patch.
\end{lemma}
\begin{proof}
The boundary is a compact one-dimensional manifold, hence a finite
union of Jordan curves. By separation and connectedness of both
the domain and its complement there is just one curve. Orient it
counterclockwise. Let $J_{\rm rot}$ denote rotation through
$\pi/2$. For a chart with inward direction $v$ its horizontal
coordinate is $X=(-J_{\rm rot}v)\cdot z$. It increases along the oriented arc.

\subhd{Joining charts}
Choose a cyclic subdivision into finitely many arcs, each compactly
contained in a chart. Use the constant one-form $v\cdot dz$ on each
arc away from small, pairwise disjoint transitions at its ends.
In an overlap let $v,w$ be the two inward directions. They cannot
be opposite, since both horizontal coordinates increase on the arc.
If they coincide no transition is needed. Otherwise
$s=(w-v)\cdot z$ is a nonzero multiple of the sum of the two horizontal
coordinates, so it is strictly monotone there. Interpolate by
\[
              v\cdot dz+\chi(s)\,ds
                 =[(1-\chi(s))v+\chi(s)w]\cdot dz ,
\]
where $\chi$ ranges from zero to one in the order of traversal and
is constant near the ends. This form is closed. By shrinking the
neighborhoods of the subarcs, adjacent definitions agree on open
overlaps where the cutoff is constant, and nonadjacent neighborhoods
are disjoint. This gives a smooth closed form on a collar, nonzero
on the boundary. We can take the collar to be a topological annulus
by the Jordan--Schoenflies theorem.

\subhd{Correcting the period}
Reserve a short subarc wholly in a constant part of this construction.
For each of the two signs there is a graph direction on a subarc
there with a strict change of height of that sign between its ends.
Indeed a nonmonotone graph already has a rise and a fall. If the
graph is nondecreasing and nonconstant, take a secant of angle
$\theta\in(0,\pi/2)$ and rotate the horizontal axis through angles
on either side of $\theta$ in $(0,\pi/2)$. Projection on the new
axis is strictly increasing along the graph, and the two signed
height differences are opposite. Use negative angles for a
nonincreasing graph and small opposite angles for a constant graph.

In these new coordinates $(X,Y)$ let the graph be $Y=g(X)$ with
endpoints at $a<b$. Let $\beta\ge0$ be smooth of integral one,
supported strictly between $g(a)$ and $g(b)$. Let $\xi\ge0$ be
smooth, supported in $(a,b)$ and equal to one except in small end
intervals where $g$ avoids $\supp\beta$. The form
\[
                         \xi(X)\beta(Y)\,dY
\]
is closed on a sufficiently thin collar, since $\xi'\beta=0$ there.
Use it only in this chart, extending by zero near the ends and
off the subarc. Its period is $\operatorname{sgn}(g(b)-g(a))$.
For a nonrectifiable boundary the period here means the sum of
differences of local primitives at successive endpoints. This is
unchanged under homotopy and equals the period on a smooth generator
of the collar. The computation follows by using a primitive of
$\beta$ on the middle interval and constants at both ends.

Add a nonnegative multiple of the correction with the required
sign to cancel the original period. On its support the two active
directions cannot be opposite. Thus the form remains nonzero.
Zero period gives a single-valued primitive $\psi$. Compactness
gives the lower bound for its gradient on a smaller collar.
\end{proof}

\begin{lemma}[Interior observation]\label{core}
For every fixed disk $D\Subset\Omega$ one has
$\int_Du^2\ge e^{-C_{\Omega,D}K}$.
\end{lemma}
\begin{proof}
Set $\phi=e^{A\psi}$ with $A$ fixed sufficiently large that
$B=|\g\phi|^2\ge c$ and $\Delta\phi\ge c$ on a closed smaller
collar. All derivatives needed below are bounded on it.
Put $X=\g\phi/B$. Multiplying by a smooth nonnegative cutoff
equal to one near the boundary and on the support used below,
extend $X$ smoothly by zero off the original collar.

\subhd{One-sided integration by parts}
The positive flow $\Phi_h$ of $X$ preserves $\Omega$ for small
$h\ge0$. Indeed on a smaller graph neighborhood the Euler step
$z\mapsto z+hX(z)$ is a composition of positive translations along
the available directions with the coefficients frozen at $z$.
For sufficiently small $h$ these translations stay in the chart.
A finite cover gives a uniform step size. Taking limits of Euler
polygons yields $\Phi_h(\Omega)\subset\overline\Omega$, and the
flow is open and $\operatorname{int}(\overline\Omega)=\Omega$, so
the image lies in $\Omega$.
For $f\in H^1_0(\Omega)$ with $\Delta f\in L^2(\Omega)$, extend $f$
by zero and put $f_h=f\circ\Phi_{-h}$. Approximation by compactly
supported smooth functions shows that $f_h\in H^1_0(\Omega)$.
The difference quotient $(f-f_h)/h$ converges in $L^2$ to
$X\cdot\g f$. By testing and then changing variables,
\begin{align}
 -2\int \Delta f\, X\cdot\g f
 &\ge \lim_{h\downarrow0}
       \frac{\int|\g f|^2-\int|\g f_h|^2}{h} \notag\\
 &=\int \big(DX+DX^{\mathsf T}-(\diver X)I\big)\g f\cdot\g f .
 \label{flow}
\end{align}
Indeed $2a\cdot(a-b)\ge |a|^2-|b|^2$, and the inverse transpose
of $D\Phi_h$ is $I-hDX^{\mathsf T}+O(h^2)$.
This argument avoids any normal derivative on the rough graph.

\subhd{A planar estimate on the collar}
Let $v\in H^1_0(\Omega)$ with $\Delta v\in L^2$ be supported where the
cutoff in $X$ equals one in the smaller collar with $\Delta\phi\ge c$. Set $f=e^{\tau\phi}v$,
$n=\g\phi/\sqrt B$ and write
\[
 e^{\tau\phi}(\Delta+\lambda)v=Sf+Tf-\tau(\Delta\phi)f,\qquad
 Sf=\Delta f+(\tau^2B+\lambda)f,\quad
 Tf=-2\tau\g\phi\cdot\g f .
\]
On this support direct differentiation in the frame $(n,J_{\rm rot}n)$ gives
\[
 DX+DX^{\mathsf T}-(\diver X)I
          =\frac{\Delta\phi}{B}(I-2n\otimes n).
\]
Applying \eqref{flow} and integrating the zero-order term yields
\begin{align*}
 2\int B^{-1} Sf\,Tf
 &\ge 2\tau\int\frac{\Delta\phi}{B}
       (|\g f|^2-2|n\cdot\g f|^2)\\
 &\quad +2\tau^3\int
       \left(\Delta\phi+\frac{\lambda}{\tau^2}\diver X\right)f^2 .
\end{align*}
For $\tau\ge C K$ the last coefficient in parentheses is bounded
below by a positive constant. The square $B^{-1}|Tf|^2$ absorbs
the negative normal term. The cost is at most $C\tau^2\int f^2$ for
the residual $-\tau(\Delta\phi)f$. Absorbing this cost into the cubic
term proves
\begin{equation}\label{cc}
            \tau^3\int e^{2\tau\phi}v^2
               \le C\int e^{2\tau\phi}|(\Delta+\lambda)v|^2 .
\end{equation}
Use $v=\chi u$, where $\chi$ is one near the boundary and supported
in this collar. The commutator is supported in a fixed compact
interior set. Caccioppoli on a slightly larger compact set $E$
bounds its squared norm by $CK^2\int_Eu^2$. Enlarge $E$ to include
the region where $\chi\ne1$ inside $\Omega$. Since the oscillation of
$\phi$ is bounded, \eqref{cc} with $\tau=CK$ gives
$1\le e^{CK}\int_E u^2$.

\subhd{Interior transfer}
For the lift and ball masses of Section~\ref{paths}, now in
dimension three, direct integration gives
\begin{equation}\label{lift}
 s e^{-2Ks}\int_{B_{s/2}(z)\cap\Omega}u^2
 \le I_z(s)\le 2s e^{2Ks}\int_{B_s(z)\cap\Omega}u^2 .
\end{equation}
On interior balls $\log I_z(s)$ is convex in $\log s$ by the
harmonic expansion. Cover $E$ by a finite family of small disks with
eightfold disks in $\Omega$ and apply \eqref{lift}. Some fixed-size
lift ball has mass at least $e^{-CK}$. The mass of any ball of
bounded radius at height zero is at most $e^{CK}$. Use a fixed
chain of interior balls to reach $D$. At each step log-convexity
transfers the lower bound from a previous ball contained in the
doubled new one, using $I_z(2s)^2\le I_z(s)I_z(4s)$.
Initial shrinking by a fixed factor uses the same inequality
finitely many times. Only finitely many initial disks and paths
are needed. Project by \eqref{lift}. Constants are uniform for
disks of fixed positive radius with centers in a compact interior set,
by a finite cover.
\end{proof}

\subsection{A pole in conformal coordinates}
We now use the periodic charts of Section~\ref{paths}.
After a conformal change of variables $F$, the spectral term
becomes $\lambda |F'|^2$. Uniform bounds on $F'$ up to the
boundary are unavailable. Two ingredients will be needed to
adapt the phase to this coefficient. Lemma~\ref{lem:gaugesolve}
solves a first-order equation while controlling the size and
derivatives of its solution. Lemma~\ref{lem:holo} constructs the
initial holomorphic field, including a quantitative margin in
the sign of its boundary trace.
The definitions of the spaces $X,Y,Z$ and the proof of the
first-order estimate are collected in Appendix~\ref{sec:gaugesolve}.
The large constant $M$ in the multiplier calculation below is
independent of the subdivision factor in Lemma~\ref{shrink}.

\subhd{A holomorphic field with a boundary inequality}
Consider a translated and rescaled smooth graph chart $F$ on
$\mathbb H$. We require that $D=F'$ is bounded for the given chart,
$\operatorname{Re}D>0$ up to the real line and, for
$0<\rho<1/256$,
\begin{equation}\label{eq:holosum}
 \sup_{|z|\le 1,\,y>0}y|D(z)|
       +\sum_{\rho/8\le t\le1} t|D(it)|\le\epsilon_0 .
\end{equation}
All sums in $t$ here are over dyadic scales. The constants below
are independent of $\sup|D|$ and the vertical extent of the chart.
Write $r=|z-i\rho|$, $q=|z|+\rho$.
Take a smooth function $0\le\chi\le1$ equal to one on
$1/2\le |s|\le 2$ and supported in $1/4\le |s|\le4$. For dyadic
$t$ set
\begin{align}
 P_t&=\frac{D}{1+tD},\qquad
 T_t(z)=\frac i\pi\int_{\mathbb R}
       \frac{\chi(s/t)\operatorname{Re}P_t(s)}{z-s}\,ds,
       \qquad S=\sum_{\rho/8\le t\le 1} T_t,\notag\\
 Q&=D-\frac i{z-i\rho}+\varepsilon S,\qquad
 W=D/Q,\qquad R=1-W,\qquad G=QW^2R .
 \label{eq:holodef}
\end{align}
In particular the truncation $D\mapsto P_t$ precedes localization
of its real part.

\begin{lemma}[Estimates for the corrected pole]\label{lem:holo}
For $\varepsilon>0$ sufficiently small and then $\epsilon_0>0$
sufficiently small, on $|z|<0.85$ in the closed half-plane away
from the pole one has
\begin{equation}\label{eq:holosize}
 |S|\le C/q,\qquad |Q-D|\asymp r^{-1},\qquad
 |Q|\asymp |D|+r^{-1},\qquad
 \operatorname{Re}Q(x)\ge c|G(x)|\quad(y=0).
\end{equation}
The imaginary part $\Phi_0$ of a local primitive of $Q$ is single valued.
Put $\Psi_0=\Phi_0-\operatorname{Im}F$.
For any two points $z_1,z_2$ with $0<r_1\le r_2<3/4$, where
$r_j=|z_j-i\rho|$, one has
\begin{equation}\label{eq:holosep}
 \big|\Psi_0(z_1)-\Psi_0(z_2)-\log(r_2/r_1)\big|
  \le C\varepsilon(1+\log(r_2/r_1)).
\end{equation}

On $|z|<3/4$, $r\ge\rho/256$, the following bounds hold in
the norms of Appendix~\ref{sec:gaugesolve}, after multiplication
by a cutoff equal to one there.
\begin{itemize}
\item For $U=D,Q,Q-D,G$, the logarithmic derivatives $U'/U$
have bounded $Y$ norms.
\item The fields $W,R$, their conjugates, $U/|U|$ and
$\overline U/U$ for $U=D,Q,Q-D,G,W,R$ have bounded $X$ norms.
\item For every $\tau>0$,
$E=\tau|Q|/(1+\tau^2 y^2|Q|^2)$ has bounded $Z$ norm.
For any fixed smooth $\theta$ constant on $(0,1]$ and on
$[2,\infty)$, $\theta(\tau y|Q|)$ has bounded $X$ norm.
\end{itemize}
The bounds are uniform in $\rho$ and $\tau$.
\end{lemma}

\begin{proof}
\textbf{Summation of the localized functions.}
Each $P_t$ has positive real part and
\begin{equation}\label{eq:holop}
 |P_t|\le\min(|D|,t^{-1}),\qquad
 \operatorname{Re}P_t\ge\frac{t|D|^2}{(1+t|D|)^2}.
\end{equation}
The real part of $T_t$ is nonnegative, with boundary values
$\chi(x/t)\operatorname{Re}P_t(x)$. For $|z|\le64t$ we claim
\begin{equation}\label{eq:holocom}
     |T_t(z)-\chi(x/t)P_t(z)|\le C |P_t(it)|.
\end{equation}
Use the Schwarz integral formula for the difference
$P_t(z)-P_t(it)$. After subtraction of the corresponding
localized difference, the error kernel is a constant times
\[
 (\chi(s/t)-\chi(x/t))\left(\frac1{z-s}-\frac1{it-s}\right).
\]
Its absolute value is at most $Ct/(t^2+s^2)$ by Lipschitz
cancellation for $|s|\le128t$ and subtraction elsewhere.
Integration against $\operatorname{Re}P_t(s)$ costs at most
$C\operatorname{Re}P_t(it)$ by the Poisson formula.
The same estimate for $|T_t(it)|$ follows from the support,
proving \eqref{eq:holocom}. These formulas pass to the line
by smoothness.

For $t\ge q/64$ sum the bounds $|T_t|\le C/t$ geometrically.
If any smaller $t$ occurs in \eqref{eq:holodef}, then
$\rho<q/8$ and $|z-s|\ge c q$ on all corresponding supports.
Since $\int_{-4t}^{4t}\operatorname{Re}P_t(s)\,ds
\le Ct\operatorname{Re}P_t(it)$, their sum in modulus is at most
$C q^{-1}\sum_{\rho/8\le t\le1}t|D(it)|$. This proves the first estimate
of \eqref{eq:holosize}.

\smallskip
\noindent\textbf{No cancellation and the boundary estimate.}
Since $r\le q$, the bound on $Q-D$ follows for small $\varepsilon$.
For the bound on $Q$ it suffices to treat $1/2\le r|D|\le2$,
the other cases following from the triangle inequality with
$\varepsilon$ small. In this range $y\le C\epsilon_0 r$, so
$q\le2r+2y\le3r$. If $|x|<q/4$, then $\rho-y\ge c q$ and
the real part $(\rho-y)/r^2$ of the pole term suffices.
Otherwise take dyadic $t\in[|x|/2,|x|]$. Then
$t\ge q/8$, $\chi(x/t)=1$, and \eqref{eq:holop} gives
$\operatorname{Re}P_t(z)\ge c/q$. By \eqref{eq:holocom}
the error is at most $C\epsilon_0/q$. Thus
$\operatorname{Re}S\ge c'/q$. The negative part of the real
part of the pole is at most $y/r^2\le C\epsilon_0/q$.
Choosing $\epsilon_0$ small after $\varepsilon$ gives the result.

On the line $r\asymp q$ and
\[
 |G|=|D|^2|Q-D|/|Q|^2\asymp
          r|D|^2/(1+r|D|)^2.
\]
For $|x|<q/4$ the real pole contribution is at least $c/q$.
Otherwise use the same $t$ as above and the exact trace of
$\operatorname{Re}T_t$, followed by \eqref{eq:holop}.
This proves the boundary estimate without any lower bound on
$|D|$. The pole has residue $-i$, so its primitive has real
period and contributes $-\log r$ to $\Phi_0$. On each circle
join a point to the top by the arc in the upper half-plane.
The integral of $|S|$ over such an arc is bounded by a constant,
and the integral between the two top points along the vertical
line is at most $C\log(r_2/r_1)$. Since the primitive of $D$
contributes exactly $\operatorname{Im}F$ to $\Phi_0$, this proves
\eqref{eq:holosep} for the reduced function $\Psi_0$.

\smallskip
\noindent\textbf{Logarithmic derivatives.}
We use the following local observation. If a holomorphic function
$L$ on $B_{0.85}^+(0)$ has one component bounded by an absolute
constant, then on $B_{0.81}^+(0)$ one has
\begin{equation}\label{eq:hololog}
 y^m|L^{(m)}|\le C_m\quad(m\ge1),\qquad
 y|L'|^2\,dA\ \text{is Carleson with bounded norm}.
\end{equation}
The first assertion follows from interior harmonic estimates
and the Cauchy--Riemann equations. For the second, call the bounded
component $l$. Test $\Delta(l^2)=2|L'|^2$ against
$(y-\delta)_+$ times a smooth cutoff equal to one on the box of
interest and supported in its double, with derivatives of orders
one and two bounded by $C/|I|$ and $C/|I|^2$. The total variation
of the Laplacian of the test is $O(|I|)$. Let $\delta\downarrow0$.
This treats boxes of sufficiently small absolute side length
intersecting $B_{0.81}^+(0)$. For larger boxes cover the bottom
strip by finitely many such boxes and use interior bounds on
the remaining compact part.

Introduce
\[
 J=\frac{z-i\rho}{z+i\rho},\qquad
 T=\frac i{z+i\rho},\qquad
 \Lambda=(\sqrt D+\sqrt T)^2,
\]
using square roots with positive real part. Both roots have
argument between $-\pi/4$ and $\pi/4$, so
$\operatorname{Re}\Lambda>0$ and
$|\Lambda|\asymp |D|+1/q$. Moreover
\[
 |QJ|\asymp |\Lambda|,\qquad |(Q-D)(z-i\rho)|\asymp1.
\]
Indeed $|J|\asymp r/q$. Where $r<\rho/2$ use
$|D|\le C\epsilon_0/\rho$ and elsewhere use $r\asymp q$.
The products with the pole removed extend holomorphically and
do not vanish at $i\rho$. Thus
\[
 \log D,\quad\log T,\quad\log\Lambda,\quad
 \log(QJ/\Lambda),\quad\log((Q-D)(z-i\rho))
\]
admit single-valued holomorphic branches on the half-disk.
The first three have bounded imaginary part and the last two
bounded real part. They obey \eqref{eq:hololog}. On
$r\ge\rho/512$ the remaining logarithmic derivative satisfies
\[
 |J'/J|\le C\rho/q^2,\qquad
 y^m|(J'/J)^{(m)}|\le C_m\rho/q^2\quad(m\ge1).
\]
The measure $y\rho^2 q^{-4}\,dA$ is Carleson. Its full mass is
$O(\rho)$ by scaling, and on a box of length $\ell\le\rho$ its
mass is at most $C\ell^3/\rho^2$.
Together these estimates prove the logarithmic derivative bounds
for $D,Q,Q-D$ and their products and quotients. Explicitly,
$(z-i\rho)^{-1}=J'/J+(z+i\rho)^{-1}$, the second term being $-T'/T$,
and $G=D^2(Q-D)/Q^2$. For bounded quotients $W,R$ and for phases
$U/|U|$, $\overline U/U$, the chain rule gives the corresponding
bounds on the first derivative and all higher scaled derivatives.

\smallskip
\noindent\textbf{The transition scale.}
On $r\ge\rho/512$ one has $|Q|\asymp|\Lambda|$, so
$E\asymp h(\varsigma)/y$, where
\[
 \varsigma=\log(\tau y|\Lambda|),\qquad
 h(t)=\frac{e^t}{1+e^{2t}},\qquad
 H(t)=\int_0^t h(s)\,ds .
\]
The function $H$ is bounded. On the whole small half-disk,
including the pole,
\[
 \frac{h(\varsigma)}{y}
     =\partial_y H(\varsigma)-h(\varsigma)\partial_y\log|\Lambda|.
\]
Integrate over $I\times(\delta,|I|)$ for a small box as above
inside $B_{0.81}^+(0)$. The first term costs $C|I|$.
The second is bounded in modulus by
$h(\varsigma)/(2y)+C y|\Lambda'/\Lambda|^2$.
Absorb, invoke \eqref{eq:hololog} and let $\delta\downarrow0$.
Larger boxes are handled by the same finite covering as before.
This proves the Carleson bound for $E\,dA$ on the indicated region.
The logarithmic derivative estimates and bounded derivatives of
$h$ give $y^{m+1}|\nabla^m E|\le C_m$. The derivatives of
$\theta(\tau y|Q|)$ of order $m\ge1$ are bounded by $C_m y^{-m}$
and supported where $E\asymp1/y$, proving the required energy bound.

Finally multiply by smooth cutoffs in $|z|$ and $r/\rho$, equal to
one on the stated region and supported where $|z|<0.79$ and
$r>\rho/512$. Their positive order derivatives are uniformly
bounded after scaling by the corresponding power of $y$.
Their first derivatives times $dA$ are uniformly Carleson
in absolute value, since the inner transition has density bounded
by $C/\rho$ on a disk of radius $C\rho$ and the outer one is at
fixed scale. The preceding bounds therefore imply the asserted
norm estimates by the product rule, using one further scaled
derivative for each local H\"older seminorm.
\end{proof}

\section{The Dirichlet Carleman estimate}\label{mult}
The calculation leading to \eqref{cc} suggests using the vector field
$\nabla\phi/|\nabla\phi|^2$. Its spectral contribution after
conformal change of variables involves the divergence of
$|F'|^2\nabla\phi/|\nabla\phi|^2$, which need not be bounded
even at fixed frequency as the graph is approximated.
We subtract a divergence-free vector from this field. The error
has a size controlled by the boundary margin in Lemma~\ref{lem:holo}.
To handle its derivatives we also prescribe a correction to
$\Delta\phi$. Proposition~\ref{trans:car} proves the estimate
assuming this prescription, and Section~\ref{sec:construct}
solves the resulting equation.

In this section $M$ denotes a large fixed multiplier constant.
The symbol $Z$ for a vector in the multiplier calculation will be
distinguished from the norm $\|\cdot\|_Z$ by context.
\subsection{The radial perturbation and the planar multiplier}
We work on a supporting annulus
\[
   \mathcal V=\{z=x+iy\in\mathbb H:\rho/64<r<r_0\},
   \qquad r=|z-i\rho|,\qquad 6\rho<r_0\le 1/2 .
\]
The derivative estimates used below are
\begin{equation}\label{trans:input}
 |Q|\asymp |D|+r^{-1},\qquad |Q-D|\asymp r^{-1},\qquad
 y^j|\nabla^j V|\le C |V|
 \quad(V=D,Q,Q-D,\ j=1,2).
\end{equation}
Here $D=F'$, $Q$ is given by \eqref{eq:holodef}. In particular $D,Q,Q-D$ are nonvanishing.
We identify a real vector $V=(V_x,V_y)$ with $V_y+iV_x$,
so that $\nabla\phi$ is represented by $2i\partial_z\phi$.
Write
\[
 W=D/Q,\quad R=1-W,\quad G=QW^2R,\quad g=|G|,
 \quad p_0=|Q|,\quad t=\tau y p_0,\quad
 E=\frac{\tau p_0}{1+t^2}.
\]
Thus $|W|+|R|\le C$, $g\le C/r$ and $g\le Cp_0$.
Choose a smooth function $\theta(t)$ in $[0,1]$, zero for
$t\le1$ and one for $t\ge2$. For $s=r/\rho$ put
\[
 \psi=\delta\int_s^\infty (6-v)_+^4\,\frac{dv}{v},\qquad
 b_1=\Delta\psi=\frac{4\delta(6-s)_+^3}{\rho^2s},\qquad
 p_\psi=2i\partial_z\psi .
\]
This formula applies on $\mathcal V$. One can extend $\psi$
inside the excluded disk by cutting it off below $s=1/256$.
On $1/64\le s\le4$, $b_1\ge c\delta/\rho^2$, while throughout
$\mathcal V$ we have
\begin{equation}\label{trans:bump}
 0\le b_1\le C\delta/r^2,\qquad
 |\nabla^j p_\psi|\le C\delta/r^{1+j},\qquad
 y^j |\nabla^j(p_\psi/Q)|\le C\delta |R|\quad(0\le j\le 2).
\end{equation}
Indeed $y\le r+\rho\le65r$. At the real line $\psi_y\ge0$.

Let $a=\lambda_{\mathrm{scaled}}/\tau^2>0$ and $b=M a g E$.
Suppose a real phase $\phi$ satisfies
\begin{equation}\label{trans:phase}
 p=2i\partial_z\phi=Q+p_\psi+aGh,\qquad
 \Delta\phi+\operatorname{div}(\theta Z)=b_*,
 \qquad b_*=b+b_1 .
\end{equation}
We require $\partial_y\phi\ge0$ for all sufficiently small
positive $y$ on any closed supporting range of radii.
No boundary continuity of the corrected gradient is required.
Here $P=\nabla\phi$, $B=|P|^2$, $m=|D|^2/B$,
$A=\sqrt{1+a m}$, and $L$ is the real vector represented by
$D^2/Q$. Define
\[
 \mathcal C=mP-L,\qquad
 Z=(A-1)P-(\sqrt{1+a}-1)L .
\]
Holomorphy gives $\operatorname{div} L=0$.
We assume $y^j|\nabla^jh|\le C_M$ for $0\le j\le2$.
The constants below are independent of $M$ once $a C_M$ is small
enough. We take $\delta>0$ small and fixed.

\begin{lemma}[Bounds for the coefficients]\label{trans:coefs}
For $a$ and $a C_M$ sufficiently small, $\sqrt B\asymp p_0$ and
\begin{equation}\label{trans:Z}
 y^j\big(|\nabla^j\mathcal C|+a^{-1}|\nabla^j Z|\big)
 \le Cg,\qquad 0\le j\le2.
\end{equation}
\end{lemma}
\begin{proof}
Write $p=Q(1+v)$ with $v=p_\psi/Q+a W^2 R h$.
The product rule and \eqref{trans:input}--\eqref{trans:bump} give
$y^j|\nabla^j v|\le C(\delta+aC_M)|R|$ for $0\le j\le2$.
In particular $|v|\le1/2$. In our vector convention
$\mathcal C$ is represented by
\[
 D\left(\frac{\overline W}{1+\overline v}-W\right).
\]
For $j\le2$, $y^j|\nabla^j(\overline W-W)|$ is bounded by
$C\min(|W|,|R|)\le 2C|WR|$, since
$\overline W-W=R-\overline R$ and $W+R=1$.
The $v$ correction in parentheses obeys the same estimate.
This proves the bound for $\mathcal C$, as $|D W R|=g$.
Moreover $m=|W|^2/|1+v|^2$ implies
$y^j|\nabla^j(m-1)|\le C|R|$ for $j\le2$.
Use
\[
 \frac Za=\frac{\mathcal C}{1+A}
       +L\left(\frac1{1+A}-\frac1{1+\sqrt{1+a}}\right).
\]
The bracket and its first two scaled derivatives are bounded by
$C a |R|$. Now $|L||R|=g$ and $y^j|\nabla^j L|\le C|L|$,
which proves \eqref{trans:Z}.
\end{proof}

\begin{proposition}[Multiplier estimate]\label{trans:car}
Take $M$ large enough, then $a$ and $a C_M$ sufficiently small,
and $\tau\ge\tau_0$. For a real function $u$ with zero trace on
the real line and compact radial support in $\mathcal V$, we have,
with $f=e^{\tau\phi}u$, $n=P/\sqrt B$, $f_n=n\cdot\nabla f$,
\begin{equation}\label{eq:wall}
 \int_{\mathcal V}\left(\tau^3 b_* f^2
     +\frac{\tau b_*}{B}|\nabla f|^2+\tau^2|f_n|^2\right)
 \le C\int_{\mathcal V}B^{-1} e^{2\tau\phi}
    |(\Delta+\lambda_{\mathrm{scaled}}|D|^2)u|^2 .
\end{equation}
The calculation is for the smooth approximants, with $u$ locally
$H^2$ up to the straight wall on the supporting annulus.
\end{proposition}
\begin{proof}
Let $d=\Delta\phi-b_*=-\operatorname{div}(\theta Z)$,
$Q_0=d/B$. The transition $t\asymp1$ occurs at
$y\asymp(\tau |Q|)^{-1}$. On $t\le1$ we have $d=0$. On $t\ge1$,
\eqref{trans:Z} and $y^j|\nabla^j\theta|\le C$ for $j=1,2$
give
\[
  |d|+y|\nabla d|\le Ca g/y,\qquad
  |Q_0|+y|\nabla Q_0|\le Ca g/(yB).
\]
Here $y|\nabla B|\le CB$. For $t\ge1$ we have
$b\asymp M a g/(\tau y^2p_0)$ and everywhere
$b_*\le C(M a\tau+\delta)B$. It follows that
\begin{align}
 \frac{|\Delta\phi|}{\tau B}
   +\frac{|\Delta\phi|^2}{\tau B b_*}
       &\le C(M a+\delta/\tau),\nonumber\\
 \frac{B Q_0^2}{\tau b_*}&\le C a/M,
 &\frac{\sqrt B |\nabla Q_0|}{\tau b_*}&\le C/M .
 \label{trans:small}
\end{align}
For example $d^2/(\tau B b_*)\le C a g/(Mp_0)\le Ca/M$.
This computation differentiates only $d$, with no derivative of $b_*$.

Put $X=P/B$.
The conjugated operator is $Sf+Tf+\mathcal R f$, where
\[
 Sf=\Delta f+\tau^2(B+a|D|^2)f,\qquad
 Tf=-2\tau P\cdot\nabla f,\qquad \mathcal R f=-\tau\Delta\phi\, f .
\]
In the frame $n,J_{\rm rot}n$ one verifies
$DX+DX^{\mathsf T}-(\operatorname{div} X)I
 =(\Delta\phi/B)(I-2n\otimes n)$.
Integration by parts gives
\begin{align*}
 2\int B^{-1}Sf\,Tf
 &=2\tau\int\frac{\Delta\phi}{B}
     (|\nabla f|^2-2|f_n|^2)
    +2\tau^3\int \operatorname{div}(A^2 P) f^2
    +\text{wall contribution}.
\end{align*}
The last contribution is nonnegative in the limiting calculation
justified below. Keep the part $b_*/B$ in the
full-gradient term and integrate the rest by
\[
 \int Q_0|\nabla f|^2
   =\tau^2\int A^2d f^2
       -\int Q_0 f\,Sf-\int f\nabla Q_0\cdot\nabla f .
\]
The reason for retaining $b_*/B$ is that it will also
control a tangential derivative near the real line. The mass
coefficient after this integration is
$\mathcal T=\operatorname{div}(A^2 P)+A^2d$.
The identities
\[
 \operatorname{div}(AP)=\Delta\phi+\operatorname{div}Z,\qquad
 a\operatorname{div}\mathcal C
  =2A\operatorname{div}Z-(A-1)^2\Delta\phi
\]
follow by writing $A^2-1=am$ and using
$\operatorname{div}L=0$. In particular
$\operatorname{div}(A^2P)=2A\operatorname{div}(AP)-A^2\Delta\phi$.
Substitution of $d=-\operatorname{div}(\theta Z)$ gives
\begin{align*}
 \mathcal T
 &= (2A-A^2)b_*+2A(1-\theta)\operatorname{div}Z
                          -2A\nabla\theta\cdot Z\\
 &= (2A-A^2)b_*-2A\nabla\theta\cdot Z
          +(1-\theta)\big(a\operatorname{div}\mathcal C
                            +(A-1)^2\Delta\phi\big).
\end{align*}
On $1\le t\le2$,
$|\nabla\theta\cdot Z|+a|\nabla\theta\cdot\mathcal C|\le C b/M$.
Also $|\Delta\phi|\le Cb_*$ for $t\le2$.
The term involving $\operatorname{div}\mathcal C$ is integrated
once more, with vanishing wall term,
\[
 a\int(1-\theta)\operatorname{div}\mathcal C\, f^2
   = a\int\nabla\theta\cdot\mathcal C\, f^2
          -2a\int(1-\theta)\mathcal C\cdot\nabla f\, f .
\]
On $t\le2$, $b\ge c M a g\tau\sqrt B$, whence
\[
 4\tau^3 a |\mathcal C| |\nabla f| |f|
 \le \frac{C}{M}
      \left(\tau^3 b_* f^2+\tau b_* B^{-1}|\nabla f|^2\right).
\]
Since $2A-A^2=1-O(a^2)$, these estimates bound $2\tau^3\int
\mathcal T f^2$ from below by
\[
 (2-Ca^2-C/M)\tau^3\int b_* f^2
   -(C/M)\tau\int b_*B^{-1}|\nabla f|^2 .
\]

Finally $B^{-1}|Tf|^2=4\tau^2|f_n|^2$ absorbs the negative normal
term by \eqref{trans:small}. The remaining errors satisfy
\begin{align*}
 2\tau |Q_0 f\,Sf|
  &\le \tfrac12 B^{-1}|Sf|^2+2\tau^2 B Q_0^2 f^2,\\
 2\tau |f\nabla Q_0\cdot\nabla f|
  &\le \tau b_* B^{-1}|\nabla f|^2
                  +\tau B |\nabla Q_0|^2 b_*^{-1} f^2 .
\end{align*}
The last terms on both lines cost at most
$C(a/M+M^{-2})\tau^3 b_* f^2$ together.
The bound $B^{-1}|\mathcal R f|^2\le C(Ma+\delta/\tau)\tau^3 b_* f^2$
and $|Sf+Tf|^2\le2|Sf+Tf+\mathcal R f|^2+2|\mathcal R f|^2$
now prove \eqref{eq:wall} with the choices in the statement.
To justify the integrations at the wall, first take $u$ smooth
with zero trace and integrate on $y>\varepsilon$. At fixed smooth
chart, parameters and supporting range of radii, $|P|$ is bounded
above and below, and in a sufficiently thin collar $\theta=Q_0=0$,
so $\Delta\phi=b_*$ is bounded. The phase is bounded there by
integration of its bounded gradient. Consequently on $y=\varepsilon$
we have $f,\partial_x f=O(\varepsilon)$ and
$\nabla f,\Delta f=O(1)$. In the first integration by parts the
boundary integrand on this line is
\[
 2\tau (X\cdot\nu)|\nabla f|^2
    -4\tau \partial_\nu f\, X\cdot\nabla f
    -2\tau^3(A^2P\cdot\nu)f^2
  =-2\tau (X\cdot\nu)|\partial_\nu f|^2+O(\varepsilon).
\]
The leading term is nonnegative by the collar sign. All other
boundary terms are $O(\varepsilon)$. Dropping the nonnegative
term and letting $\varepsilon\downarrow0$ proves the estimate.
For a fixed chart the right side is continuous in the local
$H^2$ norm on the supporting annulus, and the left side is
continuous there in $H^1$. Odd extension of a zero-trace
$H^2$ function through the line and convolution by an even
mollifier give the required density.
\end{proof}

\subsection{Construction of the phase}\label{sec:construct}
The phase depends on both $\tau$ and the spectral parameter. We
retain the radial perturbation in its equation throughout. Fix
the constant $M$ of Proposition~\ref{trans:car} first. Constants
$C_M$ may depend on it. Take $r_0=1/2$.
Use a smooth real radial cutoff $\xi$ equal to one for
$\rho/64\le r\le 1/2$ and supported in $\rho/128<r<3/5$,
with fixed profiles at the two scales. Support can reach the line.
Continue the formula for $\psi$ down to $r=\rho/256$ before
cutting it off in the excluded disk. The quartic positive part in the
radial formula gives $\psi\in C^4$ across $r=6\rho$, sufficient for
the scaled $C^{2,\beta_*}$ estimates on $p_\psi$.
The required equation is
\begin{equation}\label{eq:nonlinear}
 \bar\partial h=\mathcal F(h)
  :=\frac{i\xi}{2G}\left(MgE-\operatorname{div}
                       \left(\theta\,\frac{Z(h)}a\right)\right).
\end{equation}
The factor $i/2$ reflects the identity
$\bar\partial(2i\partial\phi)=i\Delta\phi/2$. We set the right
side to zero off the cutoff.
Compute the real vector $Z(h)$ from $p=Q+p_\psi+aGh$,
whether or not the latter is already a gradient.

\subhd{Estimates for the data}
Use the spaces of Appendix~\ref{sec:gaugesolve}. For estimates of a
field on the support of $\xi$, multiply by a further cutoff, one
near $\supp\xi$, supported where $r>\rho/256$ and $|z|<3/4$.
These cutoffs have bounded $X$ norm, and their gradients have
bounded $Z$ norm. The inner change has derivative $O(1/\rho)$ on
a disk of radius $O(\rho)$ at height $O(\rho)$ and the other
change is on a fixed scale. The function
\[
       J_0=\frac{p_\psi}{Q-D}
\]
has bounded $X$ norm there. On its support $r\asymp\rho$ with
fixed comparison constants. The numerator times $\rho$ has
the required scaled regularity and gradient $O(1/\rho)$.
Differentiating the reciprocal of $\rho(Q-D)$ uses the logarithmic
derivative from Lemma~\ref{lem:holo}. Also $\theta$ has bounded
$X$ norm. Its gradient is bounded by $C/y$ on $1\le t\le2$,
where $E\asymp 1/y$, and vanishes elsewhere. The higher bounds
follow by differentiating $\log t$.

Let $\|h\|_X\le L_0$ with $a L_0$ small. Identify $Z/a$ with its
complex representative. Write
\[
 B_0=J_0+aW^2h,\qquad p/Q=1+R B_0,\qquad
 m=|W|^2/|1+R B_0|^2 .
\]
Take $\delta$ small so that $|R B_0|\le1/2$. These fields have
bounded $X$ norm locally, and differences for two inputs cost
at most $Ca\|h_1-h_2\|_X$. The same assertions hold for
\begin{equation}\label{eq:ratioZ}
 \frac{Z}{aG}
 =\frac1R\left(
    \frac{\overline W/W}{(1+\overline R\,\overline{B_0})(1+A)}
            -\frac1{1+\sqrt{1+a}}\right).
\end{equation}
Use a smooth partition in $|R|^2$. Where $|R|\ge 1/4$, use the
bounds on $\overline W/W$ directly. Where $|R|\le 1/2$, expand
the difference of the three factors in the first term from
$1,1,(1+\sqrt{1+a})^{-1}$, respectively. The first two differences
divided by $R$ are
\[
 \frac{1-\overline R/R}{W},
 \qquad
 -\frac{(\overline R/R)\overline{B_0}}
                 {1+\overline R\,\overline{B_0}} .
\]
For the third, rationalization reduces the assertion to the
same estimates for
\[
 \frac{m-1}{R}=
 \frac{-(1+B_0)-(\overline R/R)(1+\overline{B_0})
                +\overline R(1-|B_0|^2)}{|1+R B_0|^2}.
\]
This proves the assertion by the algebra and smooth composition
rules for $X$, which follow by the chain rule on scaled disks
and in the square integral of the first derivatives. Dividing each
real component of $Z/a$ by $G$ gives the same bounds, since the
conjugate term uses $\overline G/G$, also controlled by
Lemma~\ref{lem:holo}.

Put $V=\theta Z/a$ as a real vector. The identity
\[
 \frac{\xi}{G}\operatorname{div}V
   =\operatorname{div}\left(\frac{\xi V}{G}\right)
     -\nabla\xi\cdot\frac V G
     +\xi\left(\frac{V_1}G+i\frac{V_2}G\right)\frac{G'}G
\]
puts the data into the form of Lemma~\ref{lem:gaugesolve}.
Here $G'/G$ has bounded $Y$ norm after an auxiliary cutoff and is
holomorphic near the support of its coefficient. The first source
term in \eqref{eq:nonlinear} uses the $Z$ norm of $E$ and the
$X$ norm of $|G|/G$. The other undifferentiated error uses the
$Z$ norm of $\nabla\xi$. In particular the lemma supplies a solution
for $\mathcal F(0)$ of norm at most $C_M$. Applied to a difference
of right sides it supplies a solution of norm at most
$C_M a\|h_1-h_2\|_X$.

\subhd{Iteration and the trace}
Set $h_0=0$ and choose the first solution $h_1$ just described.
Inductively add to $h_n$ a solution for
$\mathcal F(h_n)-\mathcal F(h_{n-1})$ with the stated difference
bound. Taking $L_0=2C_M$ and $a$ sufficiently small, the increments
decrease geometrically with ratio at most $1/2$. The limit in $X$
solves \eqref{eq:nonlinear}. No linear selection of solutions is
used.

The field $G=D^2(Q-D)/Q^2$ extends holomorphically across the
pole, with a zero there. The product $Gh$ has purely imaginary
$\bar\partial$ derivative throughout the half-disk. In the convention
$2i\partial\phi=\phi_y+i\phi_x$, this says that its real vector
field is curl free. It is therefore the gradient of a real function
$\Phi$ on the half-disk, with
\[
 \Delta\Phi=\xi(MgE-\operatorname{div}(\theta Z/a)).
\]
If $\mathcal S'=S$, the working phase is
\begin{equation}\label{eq:phase-final}
  \phi=\operatorname{Im}F-\log r+
           \varepsilon\operatorname{Im}\mathcal S+\psi+a\Phi .
\end{equation}
Here $\varepsilon$ is the coefficient in the definition
of $Q$. This proves the equation in \eqref{trans:phase}.

On the line $\operatorname{Re}Q\ge c|G|$ and $\psi_y\ge0$.
For a fixed shifted chart and fixed pole, $G$ has no zeros on
the compact boundary portion used here. By continuity
$\operatorname{Re}Q+\psi_y\ge(c/2)|G|$ in a sufficiently thin strip.
Thus $a L_0<c/2$ gives the collar sign for
Proposition~\ref{trans:car}, without taking traces of $h$.
It is important to compare the reduced phase
$\widehat\phi=\phi-\operatorname{Im}F$.
Finally \eqref{eq:holosep} and $|\nabla\Phi|\le C_M/r$ imply
\begin{equation}\label{eq:separation}
 \tfrac12\log(r_2/r_1)-C
 \le \widehat\phi(z_1)-\widehat\phi(z_2)
 \le 2\log(r_2/r_1)+C,\qquad
 \rho/64\le r_1\le r_2\le1/2 .
\end{equation}
Indeed integrate on circular arcs to the upward radius and then
along it. The contribution of $a\Phi$ is bounded in absolute
value by $C_M a(1+\log(r_2/r_1))$ and $\psi$ is bounded on the
annulus. We decrease $\varepsilon$ first in Lemma~\ref{lem:holo},
then $\epsilon_0$, and finally $a$ after fixing the multiplier
constants. Thus $\tau\ge C(1+\sqrt{\lambda_{\mathrm{scaled}}})$
suffices. This completes the construction.

\section{Dirichlet scale comparison and the exit path}\label{comparison}
\subsection{The energy in a graph chart}
Return to the original periodic chart $F$. Set $v=u\circ F$,
$Y=\im F$ and
\[
 w=\exp(A_0 K Y),
\]
where $A_0$ is a sufficiently large absolute constant, fixed below.
It is unrelated to the coefficient $A$ of Section~\ref{mult}.
For a parent half-disk and a disk in its interior put
\begin{align}
 m(x,s)&=\sup_{B_{s/64}(p(x,s))}w|v|,\notag\\
 H(x,s)^2&=m(x,s)^2+
  \int_{B_s^+(x)} w^2
     \left(\frac{|v|^2}{s^2}
       +\frac{|\nabla v|^2}{1+K^2s^2|F'|^2}\right)dA ,
 \qquad N(x,s)=\log\frac{H(x,s)}{m(x,s)}. \label{energy}
\end{align}
We always use half-disks whose fourfold enlargements are in
the chart, with their real bases on the true Dirichlet boundary.
The energy is finite by conformal invariance of the Dirichlet
integral and boundedness of $u$ and $w$ on the patch. Unique
continuation gives $m(x,s)>0$. We keep the same weight at both
scales, including its vertical origin.

\subhd{Boundary values}
The boundary is a Jordan curve as noted in Lemma~\ref{collar}. The logarithmic
potential of $\lambda u$ extended by zero is continuous and of
finite energy on bounded sets. Indeed the kernel is locally in
$L^2$ and its gradient is locally in $L^1$. Its difference with $u$
is harmonic in $\Omega$, taking the fundamental solution of
$-\Delta$ for the potential. Pullback by a Riemann map from the
disk sends $u$ into $H^1_0(\D)$ by approximation, energy invariance
and Poincar\'e. The harmonic difference is thus the Poisson extension
of the continuous trace of the pulled back potential, by uniqueness
for the energy problem. Jordan boundary correspondence shows that
$u$ is continuous with zero boundary values. Comparison with the
Dirichlet potential of $\lambda|u|$ in an enclosing disk also gives
$\|u\|_\infty\le C_\Omega\lambda$ by the uniform $L^2$ bound for
the logarithmic kernel. The same local energy approximation gives
zero trace for $v$ on the real base.

\begin{proposition}[Weighted comparison]\label{weighted}
Let $|x'-x|\le s/4$, $s'=\rho s$, $0<\rho\le\rho_*$, with
$\rho_*$ a sufficiently small absolute constant.
Set $H=H(x,s)$, $H'=H(x',s')$, $m'=m(x',s')$ and $d=d(x,s)$.
For
\begin{equation}\label{threshold}
 \tau\ge C\big(1+K d(1+\log(1/\rho))\big)
\end{equation}
one has
\begin{equation}\label{compare}
 H'\le C\left(e^{C\tau}m'+e^{-c\tau\log(1/\rho)}H\right).
\end{equation}
Here $c,C$ are independent of the ratio of scales.
When $x'=x$ the threshold may instead be taken as $\tau\ge C_\Omega K$,
uniformly in $\rho$. There is also an interior observation estimate.
For a fixed sufficiently small $b_0>0$, let $D_b=B_{b_0/8}(ib_0)$ and
$\mathcal P=F(x'+(s/2)D_b)$. With $w_{\rm ph}(X,Y)=e^{A_0 K Y}$,
there are real numbers $U_i,U_o,L_t,L_b$ with
\begin{equation}\label{gaps}
 U_i-L_t\le C,\qquad L_t-U_o\ge c\log(1/\rho),\qquad L_b-U_o\ge1
\end{equation}
such that
\begin{align}
 e^{2\tau L_t} (H')^2
  + e^{2\tau L_b}\lambda\int_{\mathcal P}w_{\rm ph}^2u^2
 \le C\tau^2\left(
       e^{2\tau U_i}(m')^2+e^{2\tau U_o}H^2\right).
 \label{observed}
\end{align}
\end{proposition}

\begin{proof}
\subhd{Scaling and the pole hypotheses}
Use $z$ as the new conformal variable and put
\[
 \begin{gathered}
 l=s/2,\qquad Z=x'+lz,\qquad L=\frac{\tau}{A_0 K},\\
 \mathcal F(z)=F(Z)/L,\qquad D=\mathcal F',\qquad
 V(z)=v(Z),\qquad W(z)=w(Z).
 \end{gathered}
\]
In Sections~\ref{fields} and \ref{mult} take the chart to be
$\mathcal F$. Its scaled spectral parameter is $\mu^2=L^2\lambda$,
and $a=\mu^2/\tau^2\le A_0^{-2}$. Take $A_0$ large enough for
all smallness conditions on $a$. More explicitly, if the multiplier
requires $\tau\ge C_*(1+\mu)$, choose $A_0\ge2C_*$ and
$\tau\ge2C_*$. Then $C_*\mu\le\tau/2$, since $\sqrt\lambda\le K$. Then $\Delta V+\mu^2|D|^2V=0$.
The identity that makes the energy in \eqref{energy} useful is
\begin{equation}\label{extract}
             e^{\tau\phi}=W e^{\tau\widehat\phi},
             \qquad \widehat\phi=\phi-\im\mathcal F .
\end{equation}
All comparisons of phase values will use $\widehat\phi$.

On $|z|\le 2$, $y>0$, we have
$yl |F'(x'+lz)|\le C d$. Indeed for $y\le1$ use monotonicity of
$y|F'|$ on vertical lines, then compare horizontally at physical
chart height $l$ by \eqref{sp}. For $1\le y\le2$ use
\eqref{sp} on a compact range of normalized heights. Hence
\[
 \sup_{|z|\le1}y|D(z)|
  +\sum_{\rho/8\le t\le1}t|D(it)|
  \le C(1+\log(1/\rho))\,d/L ,
\]
where $t$ is dyadic. This gives \eqref{eq:holosum} under
\eqref{threshold}. When $x'=x$, the sum before division by $L$
is bounded by $C_\Omega$ by Lemma~\ref{lengths} applied at
heights $l, l/2,\ldots$. Thus $\tau\ge C_\Omega K$ suffices
even for arbitrarily small $\rho$. More precisely, apply
\eqref{dsum} with initial scale $2l$, fixed center $x$ and
$M=2$ to bound $\sum_{t\le 1} lt|F'(x+ilt)|$ uniformly
over all dyadic truncations. Increase the constants in both
thresholds to ensure $\tau\ge A_0$. Both arguments hold under a
shift $z\mapsto z+ie$, $0<e<\rho/2$, with pole height $\rho-e$.
In the second argument compare $|F'(x+il(t+e))|$ with
$|F'(x+ilt)|$ using \eqref{sp} and $e/t\le8$ in the truncated sum.
The range $(\rho-e)/8\le t<\rho/8$ contributes at most one
extra dyadic term, bounded by $Cd/L$ by \eqref{sp} and the
fixed-height comparison. In particular the constants of separation in
\eqref{eq:separation} remain absolute.

\subhd{Control of the smaller energy}
We first perform the estimates on a smooth chart with zero base
trace. The passage to the actual chart is justified below. Set
$r=|z-i\rho|$. Take a smooth radial cutoff $\chi$ changing from
zero to one on $5\rho/256<r<6\rho/256$, and back to zero on
$1/4<r<3/8$. Use fixed profiles with derivatives of orders one and
two bounded by $C\rho^{-1},C\rho^{-2}$ on the inner transition
and by $C$ on the outer one. Set $f=e^{\tau\phi}\chi V$ and
denote the right side of \eqref{eq:wall} by $\mathcal R_0$.
On
\[
 \mathcal A=\{z\in\Hp:\rho/36<r<7\rho/2\}
\]
we have $\chi=1$, $b_*\ge c\rho^{-2}$ and
$B\asymp \rho^{-2}+|D|^2$. In the new variable the smaller energy
integrand, including the Jacobian, is
\[
 W^2\left(\frac{|V|^2}{4\rho^2}
       +\frac{|\nabla V|^2}{1+4\rho^2\tau^2|D|^2/A_0^2}\right)dA .
\]
For $\tau\ge A_0$ the reciprocal in the second term is at most
$C\rho^{-2}/B$. Also
\[
 e^{2\tau\phi}|\nabla V|^2
       \le 2|\nabla f|^2+2\tau^2 B f^2 \quad\text{on }\mathcal A.
\]
By \eqref{extract} and the full gradient term in \eqref{eq:wall},
the integral over $\mathcal A$ multiplied by
$e^{2\tau L_t}$ is at most $C\mathcal R_0$, with
$L_t=\inf_{\mathcal A}\widehat\phi$.
The half-disk $|z|<2\rho$ is covered by $\mathcal A$ and the
closed disk $r\le\rho/36$, up to sets of zero area.

Fix $b_0$ small, then take $\rho_*<b_0/100$. On $D_b$ we have
$\chi=1$, $r\asymp b_0$, $|D|\le C/b_0$ by \eqref{eq:holosum}
and $p_0\asymp b_0^{-1}$, $g\asymp b_0|D|^2$ by
\eqref{eq:holosize}. Thus $E\ge c/(\tau b_0)$ and
$\tau^3 b\ge c\mu^2|D|^2$. With $L_b=\inf_{D_b}\widehat\phi$,
the observation term in \eqref{observed} is also bounded by
$C\mathcal R_0$, since $\mu^2 |D|^2\,dA$ is $\lambda$ times
physical area.

\subhd{The two transition regions}
Set $U_o$ equal to the supremum of $\widehat\phi$ on the outer
transition and $U_i$ to the larger of $L_t$ and its supremum on
the inner transition. The reduced phase separation
\eqref{eq:separation} gives \eqref{gaps}, first taking $b_0$
small, then $\rho_*$ small. The ratio of the largest target radius
to the smallest inner transition radius is an absolute constant.
The outer region lies in $|Z-x|<s$. There,
\[
 B^{-1}\le \frac{C}{1+|D|^2}
     \le \frac{C\tau^2}{1+4\tau^2 |D|^2/A_0^2}.
\]
The final denominator is exactly $1+K^2s^2|F'(Z)|^2$.
The terms $2\nabla\chi\cdot\nabla V+V\Delta\chi$ in \eqref{eq:wall}
therefore cost at most $C\tau^2 e^{2\tau U_o}H^2$ on this transition.

For the inner transition and the missing disk take $\eta=1$ on
$r\le\rho/36$ supported in $r<\rho/32$ with
$|\nabla\eta|\le C/\rho$. This larger disk defines $m'$.
One has $\rho l|F'(Z)|\le Cd$ there by the estimate for
$yl|F'(Z)|$. Testing the equation with $\eta^2 W^2 V$, or using
the identity for $\int|\nabla(\eta W V)|^2$, gives
\begin{align*}
 \int_{r<\rho/36} W^2(|\nabla V|^2+\rho^{-2}V^2)
 &\le C\int_{r<\rho/32} W^2 V^2
         (\rho^{-2}+K^2 l^2|F'(Z)|^2)\\
 &\le C(1+K^2d^2)(m')^2\le C\tau^2(m')^2 .
\end{align*}
We used $|\nabla\log W|=A_0 K l|F'(Z)|$. Since
$B^{-1}\le C\rho^2$ on the inner transition, this proves the
inner bound. It also controls the missing part of the smaller
energy including its supremum term, since $U_i\ge L_t$.
This proves \eqref{observed} in the smooth calculation.

\subhd{Exhaustion with the prescribed boundary data}
A vertical shift of the chart need not preserve the zero trace
of the original solution. To justify the preceding calculation,
keep all scale parameters fixed, write $\mathcal P_0(z)=F(x'+lz)$
and take $Q_1=B_{2/3}^+(0)$,
$\mathcal G=\mathcal P_0(Q_1)$,
$\mathcal G_e=\mathcal P_0(Q_1\cap\{y>e\})$.
Take a smooth physical cutoff equal to one on the image of the
closed half-disk of radius $1/2$ and zero near the image of the
artificial semicircle of radius $2/3$, including its endpoints.
These are separated compact sets. Its product $h$ with $u$ lies
in $H^1_0(\mathcal G)$ by approximation, with
$-\Delta h\in L^2(\mathcal G)$. Solve
\[
 -\Delta h_e=-\Delta h\ \text{ in }\mathcal G_e,
       \qquad h_e\in H^1_0(\mathcal G_e).
\]
The extensions by zero converge to $h$ in $H^1_0(\mathcal G)$
by orthogonal projection in the Dirichlet integral. Indeed the
increasing union of test spaces contains $C_c^\infty(\mathcal G)$.
The pullbacks by $\mathcal P_0$ converge in $H^1_0(Q_1)$ by energy
invariance and Poincar\'e. They also converge in
$L^2(|\mathcal P_0'|^2dA)$ by change of variables.

Use the shifted chart $\mathcal F(z+ie)$, pole height $\rho-e$
and $h_e(\mathcal P_0(z+ie))$ in \eqref{eq:wall}. The shifted
trace is zero, and local $H^2$ up to the line holds away from
the artificial boundary by Poisson regularity on a smooth patch.
The right side has an additional term
$\lambda|\mathcal P_0'(z+ie)|^2(h_e-u)(\mathcal P_0(z+ie))$
on the working support. In the shifted calculation the target
and inner cutoff radii are the corresponding multiples of $\rho-e$
in place of $\rho$, centered at $i(\rho-e)$. The outer radii
are unchanged. The weighted squared norm of the new right side
tends to zero.
Indeed $B^{-1}|\mathcal P_0'|^4\le C L^2|\mathcal P_0'|^2$
in the shifted coordinates, and the weights are uniformly bounded
for the fixed scales after normalizing $\widehat\phi$ at the point
of the upward radius with $r=1/4$. This follows from
\eqref{eq:separation} for the reduced phase and boundedness of $Y$.

For the limit, first bound the two transition integrals by
$C\tau^2 e^{2\tau U_o}$ times the corresponding portion of the
parent integral and by $C e^{2\tau U_i}$ times the inner
integral of $W^2(|\nabla V|^2+\rho^{-2}V^2)$, respectively, with
the shifted data. Use the lower bounds for the target integral
and the observation term obtained above. Translate back by $ie$.
The target pole stays fixed at $i\rho$, the radii tend to the
stated radii and the observation disk tends to $D_b$. All the
resulting integrals converge by the two strong convergences,
boundedness of the gradient weights and almost everywhere convergence
of the indicators. No convergence of the phases is needed.
The normalized four extremal values are bounded for fixed
$\rho,\tau$ and admit a convergent subsequence retaining \eqref{gaps}.
Apply the inner Caccioppoli estimate and add the missing disk
and $m'$ only after passage to the limit. This gives
\eqref{observed}. Dropping the observation term, taking square
roots and absorbing the polynomial in $\tau$ into the exponents
gives \eqref{compare} after decreasing $\rho_*$.
\end{proof}

\subsection{Starting the iteration and interior doubling}
Use a fixed finite shrunken graph cover. A point $z_0$ sufficiently
close to the boundary has a representation $z_0=F(x+ih)$ with
$h$ small in one of these charts. A parent scale $s$ can be
fixed uniformly in each chart, by compactness and uniform
continuity of the chart and its inverse on shrunken patches.
Shrink the neighborhood so that $\rho=2h/s\le\rho_*$. Put
$x'=x$ in Proposition~\ref{weighted}. At the fixed scale $s$,
\[
 H(x,s)\le e^{C_\Omega K},\qquad
 \lambda\int_{\mathcal P}w_{\rm ph}^2u^2\ge e^{-C_\Omega K}.
\]
The upper bound uses $\|u\|_\infty\le C_\Omega\lambda$,
$\int_\Omega|\nabla u|^2=\lambda$ and the fixed chart height
bound. For the lower bound, $\mathcal P$ contains a disk of
fixed positive radius in a compact subset of $\Omega$, uniformly
in $x$, by distortion and compactness. Apply Lemma~\ref{core},
using $\lambda\ge\lambda_1(\Omega)>0$. Both inequalities hold
independently of the starting height $h$.

Take $\tau=C'_\Omega K$ sufficiently large. The gap
$L_b-U_o\ge1$ absorbs the entire outer term of \eqref{observed}
into the observation term, including its polynomial factor.
Since $U_i-L_t\le C$, it follows that
\begin{equation}\label{eq:init}
             N(x,2h)\le C_\Omega K .
\end{equation}
In particular the cost of starting is uniform in the distance
to the physical boundary.

\begin{lemma}[Interior comparison in a normalized chart]\label{compact}
Given a compact set $E\subset B_1^+(0)$ and a parent $(x,s)$,
put $Y_p=Y(p(x,s))$, $d=d(x,s)$. Then
\[
 \sup_{\zeta\in E}|v(x+s\zeta)|
       \le e^{-A_0 K Y_p+C_E(1+Kd)} H(x,s).
\]
The same bound holds on a fixed slightly larger compact subset,
with the corresponding constant.
\end{lemma}
\begin{proof}
Connect $E$ to $i/2$ inside a larger compact subset of the
open half-disk. Distortion for the normalized univalent map
$(F(x+s\zeta)-F(p(x,s)))/d$ gives upper and lower bounds on
its derivative there and $|Y-Y_p|\le C_Ed$. By the quarter
theorem each point of the smaller image has a physical disk of
radius $c_Ed$ in the larger one. The integral of $u^2$ over
such a disk is at most
$C_Ed^2\exp(-2A_0 K Y_p+C_EKd)H(x,s)^2$ by the first
integrand of \eqref{energy}. The mean-value estimate for the
harmonic lift gives the claim.
\end{proof}

\begin{proof}[Proof of Proposition~\ref{grow}]
For the starting point $z_0$ put $d_0=h|F'(x+ih)|$.
Koebe gives $d_0\asymp\delta(z_0)$ in the shrunken chart.
Use Lemma~\ref{compact} at $s=2h$ with
$E=\overline B_{1/6}(i/2)$ and then \eqref{eq:init}. The weight
in $m(x,2h)$ differs from $e^{A_0 K Y_p}$ by at most factors
$e^{\pm C K d_0}$. Consequently
\[
 \sup_{B_{h/3}(x+ih)} |v|
       \le e^{C_\Omega K}\sup_{B_{h/32}(x+ih)}|v|.
\]
By Koebe growth on $B_h(x+ih)$, the image of the larger disk
contains $B_{d_0/6}(z_0)$, and that of the smaller disk lies
in $B_{d_0/28}(z_0)$. It follows that
$I_{z_0}(d_0/8)\le e^{C_\Omega K} I_{z_0}(d_0/16)$.
For the lower bound use the mean-value inequality in a ball
of radius $d_0/50$ about a maximizer on the smaller physical
disk. For the upper bound integrate the supremum estimate.
Logarithmic convexity propagates this doubling estimate to all
smaller radii. For centers in the remaining compact interior set,
a fixed small radius, Lemma~\ref{core} and \eqref{lift} give the
same conclusion. Now use, for $t\le c\delta(z)$,
\[
 M_z(2t)^2\le Ct^{-3}I_z(4t)
    \le e^{C_\Omega K}t^{-3}I_z(t)
    \le C e^{C_\Omega K}M_z(t)^2 .
\]
\end{proof}

\subsection{Choice of centers and stopping rule}\label{selection}
We now apply the iteration of Section~\ref{paths}. The number
$M$ again denotes the subdivision factor. Put $H_j=H(x_j,s_j)$,
$m_j=m(x_j,s_j)$, $N_j=\log(H_j/m_j)$ using \eqref{energy}.
Thus $\delta_j=d(x_j,s_j)$ is a physical length comparable to
$\delta(z_j)$ in the shrunken chart.

\begin{proposition}[A sequence of interior steps]\label{descent}
Assume $x_0$ lies in a smaller chart, $s_0$ is sufficiently small
and $N_0\le C_0 K$. Fix $c_{\rm stop}>0$.
One can choose $|x_{j+1}-x_j|\le s_j/4$ up to the first index
$J$ such that $\delta_J\le c_{\rm stop}/K$, with
\begin{equation}\label{sumcost}
       J+\sum_{j=0}^J (N_j+1+K\delta_j)\le C_\Omega K.
\end{equation}
For any fixed sufficiently small $\beta>0$, the points $z_0$ and
$z_J$ are connected by a finite sequence of steps in interior disks
$B_R(a)$. Both endpoints of each step belong to $B_{\beta R}(a)$,
and
the left side of \eqref{eq:stepcost} is at most $C_{\Omega,\beta}K$.
Here the constants may depend on $c_{\rm stop}$ and $C_0$.
\end{proposition}

\begin{proof}
\subhd{Choice of the center}
Take $M$ large with $1/M\le\rho_*$. All fourfold half-disks stay in
the chart because the horizontal shifts have a geometric sum. In
the following argument, constants denoted $C$ in the coefficients
of $N_j$ or $\tau$ are independent of $M$.

At a nonterminal step put $Y_j=Y(p_j)$ and
$\widehat m_j=\sup_{B_{s_j/64}(p_j)}|v|$. By Lemma~\ref{compact},
the unweighted bound in Lemma~\ref{lem:horizontal} may be taken as
\[
        H^{\rm int}_j=e^{-A_0 K Y_j+C_M(1+K\delta_j)}H_j.
\]
On the parent interior disk and on the disks defining any candidate
child supremum, $|Y-Y_j|\le C_M\delta_j$ by distortion. Thus
$\log(H^{\rm int}_j/\widehat m_j)\le N_j+C_M(1+K\delta_j)$.
Apply Lemma~\ref{lem:horizontal}, for instance on the positive
interval, and convert the resulting child supremum back to its
weighted version. We obtain a center with
\begin{equation}\label{seed}
 L_j:=\max\{0,\log(H_j/m_{j+1})\}
       \le C_1 N_j+C_M(1+K\delta_j).
\end{equation}
This use of a compact interior bound is important. The unweighted
supremum over the entire half-disk is not needed.

For this choice of center \eqref{seed} gives \eqref{startstep}
with $b_j=1+K\delta_j$. Proposition~\ref{weighted}, with
$\rho=1/M$, gives \eqref{boundstep} with exactly the same $b_j$.
Use Lemma~\ref{shrink} to fix $M$.

\subhd{Termination}
For every finite prefix, Lemma~\ref{lengths} gives
$\sum_j\delta_j\le C_\Omega$. Since
$\delta_j>c_{\rm stop}/K$ before stopping, there are at most
$C_\Omega K/c_{\rm stop}$ nonterminal indices. Thus the iteration
terminates. Summing \eqref{eq:recurrence} gives
\[
 \sum_{j=0}^J N_j\le 2N_0+
             2 C_M\left(J+K\sum_{j=0}^{J-1}\delta_j\right)
             \le C_\Omega K.
\]
This proves \eqref{sumcost}. The bound allows $J$ to grow linearly with $K$.

Finally Lemma~\ref{compact} on each fixed compact set, with a
larger constant in $H^{\rm int}_j$ as necessary, gives the
hypothesis of Lemma~\ref{commoncost}. Apply \eqref{eq:stepcost}
and \eqref{sumcost}.
\end{proof}

\subsection{A harmonic function vanishing on an arc}
\begin{lemma}[An endpoint on the unit circle]\label{arc}
Suppose $H$ is real harmonic and nonconstant on the unit disk,
continuous and zero on an open arc of length at least $a_0>0$.
Suppose that for $N\ge1$, a fixed small $\theta>0$ and all $z\in\D$,
\begin{equation}\label{fixedratio}
 \sup_{B_{\theta s}(z)}|H|\le e^{C N}
                 \sup_{B_{\theta s/8}(z)}|H|,\qquad s=1-|z|.
\end{equation}
There is a path from zero to that arc, interior except at its
endpoint, meeting at most $C' N$ zeros. Constants may depend
on $\theta,a_0$ and the constant in \eqref{fixedratio}.
\end{lemma}
\begin{proof}
Rotate so that $1$ is the midpoint of the arc. Choose $r>0$
fixed sufficiently small in terms of $a_0$ so that $H$ extends
harmonically by odd reflection $H(w)=-H(1/\bar w)$ throughout
$B_{4r}(1)$. Fix a small constant $\epsilon>0$ with
$2\epsilon<\beta$ from Lemma~\ref{segments}. Put
\[
       z_* = 1-\epsilon r,\qquad
       M=\sup_{B_{\theta\epsilon r/8}(z_*)}|H|>0 .
\]
For $w\in B_{3r}(1)\cap\D$ with $s=1-|w|$, the local supremum
on $B_{\theta s/8}(w)$ is at most
$M\exp(C N(1+\log^+(r/s)))$.
To see this, cover a path from $z_*$ to $w$ by balls centered at
successive points at distance at most $\theta(1-|z|)/8$
from the previous point $z$. The next smaller ball lies inside
the current larger one in \eqref{fixedratio}. First reach depth
$r$, move through an arc of length $O(r)$ at this depth, and
then use radial steps of geometrically changing size to depth $s$.
This uses at most $C(1+\log^+(r/s))$ comparisons.
Interior gradient estimates therefore give
\[
 \log^+\frac{r|\g H(w)|}{M}
     \le C N\left(1+\log^+\frac{r}{|1-|w||}\right)
\]
inside $B_{2r}(1)$ off the circle, using reflection for exterior
points. The right side has integral at most $C N r^2$ on this
disk. Since $H_x-iH_y$ is holomorphic on the reflected disk,
the left side is subharmonic. The mean-value inequality gives
$|\g H|\le r^{-1}e^{C N}M$ on $B_r(1)$. Integrate from $1$,
where $H=0$. This bounds the supremum on $B_r(1)$ by $e^{C N}M$.

Now join $z_*$ to $1$ via a maximizer for $M$ in the closure
of its defining disk. Both segments stay in the unit disk except
at $1$, by convexity. The argument of Lemma~\ref{segments} applies on the reflected
disk with this maximizer as center for Jensen's formula. Its value
has modulus $M$, both segments have length at most $2\epsilon r$,
and the complexified restrictions are bounded by $e^{C N}M$
in disks of radius $c r$ independent of $\epsilon$. Taking
$\epsilon$ sufficiently small bounds the count by $C N$.
The path from the origin to $z_*$ needs only a fixed number of
interior balls. For use of Lemma~\ref{segments}, one may decrease
the inner radius in \eqref{fixedratio} by any fixed factor, at
cost $e^{C' N}$. Indeed the squared disk mass of a harmonic function
is log-convex in log radius. Its mass ratio between $\theta s$
and $\theta s/4$ is at most $e^{C'N}$ by the mean-value inequality
and \eqref{fixedratio}. Log-convexity and integration give the
claim for all smaller fixed factors. This completes the path.
\end{proof}

\subsection{The terminal graph patch}
Choose $0<d\le c_{\rm term}/K$ with $c_{\rm term}$ sufficiently small, and let $q\in\Omega$
have $\delta(q)=d$. Use orthonormal coordinates in a graph box at
a nearest boundary point, with $\Omega$ above $g$.
Fix $A=64$. Let $I$ be the component containing $q_x$ of the open set
$\{x:|x-q_x|<Ad,\ g(x)<q_y+Ad\}$. Put
\[
                     D=\{(x,y): x\in I,\ g(x)<y<q_y+Ad\}.
\]
For sufficiently small fixed $c_{\rm term}$ this stays in the graph chart by uniform
continuity and the finite shrunken cover. There is no horizontal
cut below $q$. Thus $D$ is a Jordan domain with a connected lower
graph arc of true Dirichlet boundary. There can be vertical
segments at the two ends. The disk $B_d(q)$ lies in $D$ and a
nearest boundary point lies on the lower graph, so
$\dist(q,\partial D)=d$. The artificial boundary has distance
at least $A d$ from $q$.

Let $f:\D\to D$ be conformal, $f(0)=q$. By Koebe,
$|f'(0)|\le4d$. The harmonic function
$\log(|f(\zeta)-q|/(d|\zeta|))$ extends continuously at zero
and up to the circle. Its boundary values are nonnegative and
at least $\log A$ on the artificial part. Their average is at
most $\log4$. Hence the preimage of the true arc has length
at least $2\pi(1-\log4/\log A)$. This estimate is independent of
the vertical extent of $D$.

The function $m(x,y)=\cos(\sqrt\lambda(x-q_x))$ satisfies
$1/2\le m\le1$ on $D$ if $A c_{\rm term}$ is small. It solves the same
equation, and $\diver(m^2\g(u/m))=0$. By conformal invariance
$V=(u/m)\circ f$ solves $\diver(a\g V)=0$ on $\D$ with
$1/4\le a=(m\circ f)^2\le1$. Its stream function $V^*$ satisfies
$\g V^*=aJ_{\rm rot}\g V$, where $J_{\rm rot}$ is rotation by $\pi/2$. The map $V+i V^*$ has Jacobian $a|\g V|^2$
and squared differential norm at most a fixed multiple thereof.
It is nonconstant by uniqueness and the Dirichlet arc.
The function $V$ is continuous with zero values on the true arc by the boundary argument in Section~\ref{comparison}.
By Stoilow factorization and Riemann normalization
\cite{AIM,LMNN}, $V=H\circ\chi$ with $H$ harmonic on $\D$ and
$\chi$ a uniformly quasiconformal self-map of the disk fixing zero.
The map and its inverse have uniform H\"older boundary moduli by
Mori's theorem. Consequently $H$ vanishes on an arc of length
bounded below by a positive constant.

We check \eqref{fixedratio}. Put $P=f\circ\chi^{-1}$,
$z=P(w)$ and $l=\dist(z,\partial D)\le\delta(z)$.
For small fixed $\theta>0$, $s=1-|w|$, there are constants
$0<b_1<b_2$ such that
\[
 B_{b_1 l}(z)\subset P(B_{\theta s/8}(w))
      \subset P(B_{\theta s}(w))\subset B_{b_2 l}(z),
\]
where $b_2$ can be taken arbitrarily small by first reducing $\theta$.
Indeed use disk automorphisms sending $w$ and $\chi^{-1}(w)$ to
zero. Centered disks of radii comparable to $\theta s$ become
sets sandwiched between disks with radii comparable to $\theta$ at zero.
The normalized quasiconformal map and its inverse have uniform
moduli there. The normalized conformal part obeys the Koebe
growth theorem with derivative at zero comparable to $l$.
Taking $b_2$ small enough, Proposition~\ref{grow} with finitely many
doublings and $1/2\le m\le1$ gives \eqref{fixedratio} with $N=K$ since
$u(P(w))=m(P(w))H(w)$. Lemma~\ref{arc} and $P$ now give a path
from $q$ to the graph with at most $CN$ interior zeros.

\subsection{Conclusion of the Dirichlet argument}
\begin{proof}[Proof of Theorem~\ref{depth}\,(1)]
Fix a starting point $z\in\Omega$. In a sufficiently small boundary
neighborhood write $z=F(x_0+ih)$, with $s_0=2h$, as in
\eqref{eq:init}. In the notation of Proposition~\ref{descent}
we then have $z_0=z$ and $N_0\le C_\Omega K$. If the starting
point lies in the remaining compact interior set, first connect
it to one fixed point of that boundary neighborhood by a uniformly
bounded number of interior steps at fixed positive distance from the boundary.
Indeed cover the compact set by finitely many interior disks,
join their centers to the fixed point by compact interior paths
and subdivide. Choose the disk sizes and subdivisions so that
each step has both ends in the $\beta$-subdisk of
Lemma~\ref{segments}, with outer radius at most $c\delta$ at the
center. Proposition~\ref{grow} applied a fixed number of times and
Lemma~\ref{segments} bound the total number of zeros on these
initial steps by $C_\Omega K$.

Use Proposition~\ref{descent} until its stopping index. Apply
Lemma~\ref{segments} to each step with $N$ equal to its summand
in \eqref{eq:stepcost}. The replacement paths together cost at
most $C_\Omega K$ zeros. By Koebe in the half-plane chart the
terminal point $q=z_J$ has $\delta(q)\le C\delta_J$. Fix
$c_{\rm stop}$ in Proposition~\ref{descent} so that
$C c_{\rm stop}\le c_{\rm term}$. Then $\delta(q)\le c_{\rm term}/K$
as required for the terminal patch. Append its
path with $N=K$. This includes the case $J=0$.

\end{proof}

\subsection{A fixed domain with no Dini graph at its tip}
Define $g(0)=0$, $g(X)=1/\log(e/|X|)$ for $0<|X|\le1/2$ and set
\[
     \Omega_*=\{(X,Y): |X|<1/2,\ g(X)<Y<1\}.
\]
It is homeomorphic to an open rectangle by the vertical change
$(X,Y)\mapsto (X,(Y-g(X))/(1-g(X)))$. The corners are Lipschitz
and the arc at zero is a continuous graph. Its modulus at zero
dominates $1/\log(e/t)$, whose Dini integral diverges. The same
obstruction persists under every admissible rigid change of axes.
Indeed a candidate horizontal projection has the form $aX+b g(X)$
on this arc, after subtracting its value at the tip. If $b\ne0$,
then $g(X)/|X|\to\infty$ makes this projection have the same strict
sign on both sides of zero. It has a local extremum there and
cannot be injective on an interval containing zero. If $b=0$ the
original modulus is unchanged. Thus the Dirichlet part of Theorem~\ref{main} applies even though
no choice of graph charts gives a Dini modulus at the tip.

\subhd{Scope of the Dirichlet argument}
The bound concerns a fixed domain and allows arbitrary continuous
local graph heights. The central geometric input \eqref{sp} uses
the positive real part of the derivative of a graph chart.
The proof supplies no corresponding estimate for an arbitrary
Jordan boundary or for an arbitrary simply connected open set.
It also does not estimate total nodal length or count the full
boundary contact set.

\section{Uniform estimates in Lipschitz graph charts}\label{init}
From here through Section~\ref{phase} assume \eqref{eq:robin}
with $0\le\sigma<\infty$. We keep $\lambda$ for the eigenvalue
and $K=1+\sqrt\lambda$. The bound on the Lipschitz slopes may
be arbitrarily large but is fixed. The unadorned exponent $\delta$
in these sections lies strictly between zero and one. As before,
$\delta(z)$ denotes distance to the boundary. Use $z=x+iy$,
$r=|z|$ in the chart.

\subsection{Lipschitz graphs with unrestricted slopes}

Take a finite cover by shrunken Lipschitz graph charts with slopes
bounded by a fixed finite constant $\ell$. Extend each
graph by linear interpolation off the smaller interval to a periodic
Lipschitz graph of slope at most $2\ell$. Use rigid coordinates and
a fixed rescaling to arrange period $2\pi$.
Write $g$ for the graph function in coordinates with normalized period.

Use the periodic conformal map $F$ of Section~\ref{paths} for
this graph. For a vector $v=v_x+iv_y$ with
$v_y>2\ell |v_x|$, the maps
$G_t=F^{-1}(F+tv)$, $t>0$, send the half-plane into itself.
The harmonic function $\im(G_t(z)-z)$ is periodic, nonnegative
on the line and converges uniformly to $tv_y$ at infinity by the
expansion at the disk origin. The minimum principle on a periodic
strip and differentiation at $t=0$ show that
$\im(v/F'(z))\ge0$. Varying $v$ gives
\begin{equation}\label{arg}
 |\arg F'|\le\arctan(2\ell),\qquad
 y|F''/F'|\le\delta<1 .
\end{equation}
To see the second bound, take $\arctan(2\ell)<\beta<\pi/2$
and $\delta=2\beta/\pi$. The function $(F')^{1/\delta}$ maps
the half-plane into the right half-plane. Schwarz--Pick gives
the assertion. From now on replace $F$ by
$P_0+L F$ in the rigid physical coordinates, where $L>0$ undoes
the rescaling and $P_0$ is the required translation. The estimates
in \eqref{arg} are unchanged, and $\lambda$ keeps its physical value.
Integrating \eqref{arg}
vertically from height one gives
$C^{-1}y^{\delta}\le |F'|\le C y^{-\delta}$ for $0<y\le1$
with this choice of $\delta$. Constants can be uniform over this finite atlas.

Take $x$ in the smaller real interval, $s$ small, and put
\[
 p(x,s)=x+is/2,\qquad d_s=s|F'(p(x,s))|,\qquad
 F_{x,s}(z)=\frac{F(x+sz)-F(x)}{A_0s^{1-\delta}} .
\]
The positive constant $A_0$ is fixed sufficiently large that all these
normalized charts satisfy \eqref{flat}. Their relevant half-disks
remain inside the original graph patches by uniform continuity.

By the vertical derivative bound, integration in the vertical
direction gives
\begin{equation}\label{geo}
 \dist(F(p(x,s)),\partial\Omega)\le C s^{1-\delta},
 \qquad d_s\le C s^{1-\delta}.
\end{equation}
For $D=F_{x,s}'$ we have

\begin{equation}\label{flat}
 |D|\le \epsilon_0 y^{-\delta},\qquad
 |\arg D|\le\beta<\pi/2,\qquad y|D'/D|\le\delta<1\quad\quad\text{in }B_3^+ .
\end{equation}

The sector and logarithmic derivative bounds hold in the entire
upper half-plane. We can make $\epsilon_0$ arbitrarily small by
increasing $A_0$.

Set $d=|D|$ and $V=d^2$, reflected evenly. Choose
$\epsilon>0$ with $\delta(1+\epsilon)<1$. For boxes of width and
height comparable to $l$, based at $x_0$ on the line within the
chart, one has, with $d_l=d(x_0+il)$,
\begin{equation}\label{chartint}
 \int_{|x-x_0|<C_0l,\ 0<y<C_0 l}d^{2+\epsilon}
             \le C l^2 d_l^{2+\epsilon}.
\end{equation}
The fixed enlarged boxes are taken within the chart. Indeed
$d(x+iy)\le C d_l(l/y)^\delta$ there by \eqref{flat}. If $G'=D$,
the horizontal integral of $d$ is bounded by $\sec\beta$ times the
increment of $\re G$, which is $O(ld_l)$ by paths through height $l$.
Use the pointwise bound on the remaining $1+\epsilon$ powers and
integrate in $y$. In particular $V$ has uniformly bounded
$L^{p_0}(B_2)$ norm for $p_0=1+\epsilon/2>1$ by a finite cover.

\subhd{The boundary density}
Let $F_b$ denote the restriction of a normalized chart to the
diameter. Choose $q_b>1$ with $q_b\beta<\pi/2$ and $q_b\delta<1$.
With $\varrho=|F_b'|$ we claim
\begin{equation}\label{lineint}
 F_b\in W^{1,q_b}_{\rm loc},\qquad
 \int_{|x-x_0|<C_0 l}\varrho^{q_b}\,dx\le C l d_l^{q_b}.
\end{equation}
Choose the branch with $\re(D^{q_b})\ge c |D|^{q_b}$.
On the horizontal segment at any height $0<h<l$ over this interval,
the integral of $|D|^{q_b}$ is bounded by $C$ times the modulus of
the integral of $D^{q_b}$. Move that integral to height $l$, adding
the two vertical segments. The pointwise estimate in the proof of
\eqref{chartint} and $\int_0^1 t^{-q_b\delta}\,dt<\infty$ give the
right side of \eqref{lineint}. Weak compactness and uniform convergence
to $F_b$ on compact intervals give the claim. The arc length element
is $\varrho\,dx$ by absolute continuity and injectivity. The same
proof works on the original smaller patches.

The derivative on the boundary agrees almost everywhere with the
nontangential limit $D_b$ of $D$. Indeed the bounded transform $D/(1+D)$
has almost everywhere limits by Fatou's theorem, and the local
$L^{q_b}$ bound makes the limit of $D$ finite almost everywhere
and identifies it by weak convergence. Thus $\varrho=|D_b|$.
Here and below $q_b'=q_b/(q_b-1)$, with the same prime convention
for other integrability exponents. A physical $H^1$ function pulls back into $H^1$ on smaller
half-disks by conformal invariance of the gradient and vertical
integration from an interior horizontal segment. The same estimate applied to differences shows continuity of
this pullback in $H^1$ on each smaller patch. For smooth
approximations in the physical Lipschitz chart, let $v_n$ denote
the pullbacks and $v$ their limit. On a smaller diameter $I$,
\[
 \|\operatorname{Tr}(v_n-v)\|_{L^2(I,\varrho\,dx)}^2
 \le \|\varrho\|_{L^{q_b}(I)}
       \|\operatorname{Tr}(v_n-v)\|_{L^{2q_b'}(I)}^2\longrightarrow0
\]
by \eqref{lineint} and the half-disk trace embedding. Thus the
trace in conformal coordinates agrees with the physical trace.

\subhd{Even reflection}
For an unscaled chart $F$, extend $W=u\circ F$ evenly across the
line. In distributions
\begin{equation}\label{pulled}
 \Delta W+\lambda |F'(x+i|y|)|^2 W
       =2\sigma |F_b'|W\,\delta_{\R}.
\end{equation}
Here $\delta_{\R}$ denotes line measure on $y=0$, and a product
with $W$ uses the trace. Smooth tests supported away from the
curved side push forward to bounded $H^1$ functions by conformal
invariance. Use the sum of a test and its reflection on the upper
side in \eqref{eq:robin}. The boundary term occurs twice, with the
displayed sign because the outward normal there is $-e_y$.

In normalized coordinates $W_s(z)=W(x+sz)$ satisfies
\begin{equation}\label{lineop}
 \mathcal P W_s=0,\qquad
 \mathcal P w=(\Delta+\Lambda V)w-\kappa\varrho w\,\delta_{\R},
 \qquad V=|D|^2 ,
\end{equation}
with $V$ reflected evenly, $\varrho$ the normalized density and
\[
 \Lambda=\lambda A_0^2s^{2-2\delta},\qquad
 \kappa=2\sigma A_0 s^{1-\delta}.
\]

\subhd{Local boundedness for the reflected equation}
On any disk of radius $R\le1$ in $B_2$ a weak solution of
$\mathcal P W=0$ satisfies, with fixed $C,B$,
\begin{equation}\label{local}
 \sup_{B_{R/2}}|W|+\|\nabla W\|_{L^2(B_{R/2})}
 \le C (1+\Lambda)^B R^{-1}\|W\|_{L^2(B_R)} .
\end{equation}

On rescaling to the unit disk the area coefficient has
$L^{p_0}$ norm at most $C\Lambda R^{2-2/p_0}$ by \eqref{chartint}.
For a cutoff product $v\in H^1_0$ of the unit disk, planar
interpolation gives
\[
 \|v\|_{2p_0'}^2\le C\|\nabla v\|_2^{2/p_0}\|v\|_2^{2-2/p_0}.
\]
Testing with a squared cutoff times $W$, dropping the nonnegative
line energy and applying Young's inequality yields the gradient
bound with polynomial dependence on $1+\Lambda$. For the supremum
use the distributional inequality
\[
             -\Delta |W|\le\Lambda V|W|.
\]
It follows by smooth convex approximation of the modulus with
derivative having the sign of the argument. The line term and
the gradient term have favorable signs. On a smaller disk the
right side belongs to $L^{1+\epsilon'}$ for some $\epsilon'>0$
by the gradient bound, H\"older's inequality and the planar
Sobolev embeddings. Subtract its positive Dirichlet Green
potential from $|W|$. The logarithmic kernel is uniformly
bounded in every finite integral norm and the remainder is
subharmonic. The mean-value inequality gives \eqref{local} for
any fixed smaller radius ratio. For each finite $\kappa$, continuity
follows by using the full signed source and harmonic remainder.
Indeed $\varrho W$ on the line is also locally in some
$L^{1+\epsilon'}$ by \eqref{lineint} and the trace embedding.
Split the logarithmic integral into near and far parts. This last
continuity assertion requires no uniform modulus as $\kappa$ varies.

\subsection{A weight at a prescribed radius}

Fix $\gamma_0=1/32$. For a target radius $0<s<1/32$ define
\begin{equation}\label{radial}
 \Psi_s(r)=-\log r+\gamma_0\log\frac{s^2+r^2}{1+s^2},
 \qquad
 L_s(r)=\eta_0 r^{-3/2}+\frac{4\gamma_0 s^2}{(s^2+r^2)^2}
\end{equation}
where $\eta_0$ is a small fixed positive number. For $0<r\le1$,
\begin{align}
 1-2\gamma_0&\le -r\Psi_s'(r)\le1,
 & (1-2\gamma_0)\log(1/r)&\le\Psi_s(r)\le\log(1/r),\label{radbound}\\
 \Delta\Psi_s&=\frac{4\gamma_0 s^2}{(s^2+r^2)^2},
 & r^j|\partial_r^j\Psi_s|&\le C_j\quad (j\ge1).\nonumber
\end{align}
Thus $L_s\le Cr^{-2}$ everywhere and $L_s\ge c s^{-2}$ for $0<r<2s$.
This last bound supplies the normalization for an $L^2$ average at
the prescribed scale.

\begin{proposition}[Uniform weighted estimate]\label{pole}
Fix $A>2/(1-\delta)$. Assume the global sector bound and
\eqref{flat} for the chart derivative $D$, with line density $|D_b|$.
Use the operator $\mathcal P$ in \eqref{lineop}.
Let $\Lambda\ge0$, $\kappa\ge0$, $\tau\ge C(1+\sqrt\Lambda)$ and let
$w\in H^1$ be real and even in $y$, compactly supported in $B_{1/2}$, with
$\mathcal P w\in L^2$ in distributions. There are two
choices of real even phase $\phi$ for which
\begin{equation}\label{wtd}
 \tau^3\int b_0m^2 e^{2\tau\phi}|w|^2
 \le C\int e^{2\tau\phi}|\mathcal P w|^2 .
\end{equation}
For observation $m=1$, $b_0=7/4$ and the phase differs from
$|y|+y^2-x^2/8$ by at most $10^{-5}$. For the pole, require the
support to lie in $r\ge\tau^{-A}$. For every $s\in(0,1/32)$ one may take
$m=1/r$, $b_0=\Delta\Psi_s+(\eta_0/4)r^{-3/2}$ and
$|\phi-\Psi_s|\le C$. Constants are independent of the support,
$\Lambda,\kappa,\tau$ and $s$.
\end{proposition}
The proof in Sections~\ref{sec:half}--\ref{phase}
is local and independent of the applications below.

\subsection{Scale comparison}
For real solutions of $\mathcal P W=0$ even in $y$ in $B_1$ put $H_s=\sup_{B_s}|W|$. There exist
$s_*\in(0,1/32)$ and $c_4>0$ such that for any fixed
$\eta\in(0,1/16)$ and all $0<s<s_*$ with $\eta s/4\ge\tau^{-A}$,
\begin{equation}\label{rcompare}
 H_s\le e^{C_\eta\tau}H_{\eta s}
      +e^{-c_4\tau\log(1/s)}H_1,\qquad
 \tau\ge C_\eta(1+\sqrt\Lambda).
\end{equation}
Take a smooth radial cutoff $\chi$ equal to one on $\eta s/2<r<1/4$,
zero for $r<\eta s/4$ and $r>3/8$, with derivatives of orders
$j=1,2$ bounded by $C_j r^{-j}$. On the transition annuli
$T_R$ for $R=\eta s,1$, \eqref{local} gives
\[
 \|[\Delta,\chi]W\|_{L^2(T_R)}\le C (1+\Lambda)^B R^{-1} H_R.
\]
Since the line measure commutes with a smooth cutoff,
$\mathcal P(\chi W)=[\Delta,\chi]W\in L^2$. Thus $w=\chi W$ is admissible. Put
$Q_s=(1-2\gamma_0)\log(1/s)$. The pole phase is at most
$Q_s+C_\eta$ on $T_{\eta s}$, at most $C$ on $T_1$ and at least
$Q_s-C$ for $r<2s$ by \eqref{radial}. The left side $\mathcal A$
of \eqref{wtd} and its two errors then satisfy
\begin{equation}\label{twocuts}
 \begin{split}
 c\tau^3 e^{2\tau(Q_s-C)}s^{-4}\int_{\eta s/2<r<2s}|W|^2
 &\le \mathcal A\le\mathcal R_{\eta s}+\mathcal R_1,\\
 \mathcal R_{\eta s}&\le C_\eta(1+\Lambda)^{2B}
              s^{-2}e^{2\tau(Q_s+C_\eta)}H_{\eta s}^2,\\
 \mathcal R_1&\le C(1+\Lambda)^{2B}
               e^{2\tau\sup_{T_1}\phi}H_1^2 .
 \end{split}
\end{equation}
Use $H_{\eta s}$ on the omitted disk and \eqref{local} on $B_{2s}$.
The factor $s^{-4}$ on the left cancels the two powers of $s^{-1}$
after taking square roots. Absorb the polynomial factors into
$e^{C\tau}$ and choose $s_*$ small, obtaining \eqref{rcompare}.
The outer term can be omitted whenever $\mathcal R_1\le\mathcal A/2$.

\subsection{Interior observation and even reflection}
By \eqref{local}, the pullback is bounded on each smaller disk
including its diameter. The finite atlas and interior regularity
therefore permit the normalization
\begin{equation}\label{moser}
                         \sup_\Omega |u|=1 .
\end{equation}
No uniform trace inequality in $\sigma$ is needed for this choice.

We use
\[
 H(x,s)=\sup_{B_s(x)}|W|,\qquad
 m(x,s)=\sup_{B_{s/64}(p(x,s))}|W|,\qquad
 N(x,s)=\log(H(x,s)/m(x,s)).
\]
The following comparison transfers from a small disk meeting the wall
to an interior disk. Some fixed $\eta\in(0,1/16)$ satisfies
\begin{equation}\label{bridge}
 H(x,\eta s)\le e^{C\tau} m(x,s)
                 +e^{-c\tau}H(x,s),\qquad \tau\ge C(1+K s^{1-\delta}).
\end{equation}

We prove \eqref{bridge} on the unit scale using the observation
weight in Proposition~\ref{pole}. Write $W_s(z)=W(x+sz)$.
Take an even product cutoff equal to one on
$|x'|\le1/8$, $|y'|\le h$, zero for $|x'|\ge1/4$ or $|y'|\ge2h$
in the rescaled variables, where $h=10^{-4}$.
On the side transitions the phase is at most $-10h$, and on
$B_{2\eta}$ it is at least $-h$ if $2\eta<h$ is sufficiently small.
The horizontal transitions $h\le |y'|\le 2h$ are interior to the two
half-disks, with phase at most $3h$. Apply \eqref{wtd} to the product
with $W_s$. By \eqref{local} the unweighted commutator norm on
the sides is at most $C(1+\Lambda)^B H(x,s)$. On the horizontal
transitions use instead the supremum $M_0$ on the interior rectangle
$|x'|\le 1/3$, $h/2\le y'\le 3h$, by evenness. Apply \eqref{local}
once more on $B_{2\eta}$ to conclude
\[
 H(x,\eta s)\le e^{C\tau}M_0+e^{-c\tau}H(x,s)
 \qquad(\tau\ge C(1+\sqrt\Lambda)).
\]
The polynomial factors are absorbed by the phase gaps.

To transfer $M_0$ to $m(x,s)$ join each point of that rectangle to
$i/2$ by a segment in a fixed compact subset of $B_1^+$. Koebe
distortion and the quarter theorem \cite{Duren} give image lengths
at most $C d_s$ and distance at least $c d_s$ from the complement
of the image of $B_1^+$, with the map $z\mapsto F(x+sz)$.
The image of $B_{1/64}(i/2)$ contains an interior disk of radius
$c' d_s$. Use balls in three dimensions of radius $r=c''d_s$
centered along the image at height zero, with steps at most $r$
and fourfold enlargements inside the image cylinder. For the
harmonic lift $u(X)e^{\sqrt\lambda t'}$, let $I_z(r)$ denote the
squared ball mass centered at $(z,0)$. Expansion in homogeneous
harmonic polynomials gives logarithmic convexity in $\log r$.
For successive centers
\[
 I_{z'}(r)\le I_z(2r)\le I_z(r)^{1/2}I_z(4r)^{1/2}.
\]
The mass at the starting ball about the image of $i/2$ is bounded by $Cr^3 e^{CKd_s}m(x,s)^2$,
and every fourfold mass is at most $Cr^3 e^{CKd_s}H(x,s)^2$.
After a bounded number of steps the mean-value inequality gives
$M_0\le C e^{CKd_s}m(x,s)^\alpha H(x,s)^{1-\alpha}$ for a fixed
$\alpha>0$. Use $d_s\le C s^{1-\delta}$ and Young's inequality
with an exponentially small coefficient for $H(x,s)$ to obtain
\eqref{bridge}.

\subhd{Fixed observation}\label{neuwall}
On each fixed interior ball $B\Subset\Omega$ one has
$\|u\|_{L^2(B)}\ge e^{-C_{\Omega,B}K}$. Indeed a finite collection
of patches of the size on the left of \eqref{bridge} and interior
balls covers the domain. Some member has a supremum bounded below
by a positive constant by normalization. If necessary use
\eqref{bridge} with $\tau=C_1 K$ and \eqref{moser} to obtain an
interior supremum at least $e^{-CK}$ on a fixed compact set.
A finite cover and connectedness give chains of fixed interior balls
from $B$ to this compact set. The same lift argument, starting with
$I_z(r)\le 2re^{2Kr}\|u\|_{L^2(B)}^2$ for a small initial radius,
gives the assertion. This reasoning also works with a lower bound
$e^{-CK}$ on a compact part of the domain and an upper bound $e^{CK}$
on a slightly larger part, provided only actual boundary arcs are used.

\subsection{Initialization at a prescribed distance}
For the fixed $\eta$ of \eqref{bridge}, we claim that at all real
centers in the smaller chart intervals and all sufficiently small
$s>0$ with $s\ge c_1 K^{-1/(1-\delta)}$ for fixed $c_1>0$,
\begin{equation}\label{start}
 H(x,s)\le e^{C_{\Omega,c_1} K}H(x,\eta s),\qquad
 N(x,s)\le C_{\Omega,c_1} K .
\end{equation}
Normalize at $x$ on a fixed scale $s_f$ so that the normalized
chart satisfies \eqref{flat}. In this paragraph write $W_f(z)=
W(x+s_fz)$ and $t=s/s_f$. We have $\Lambda\le C_{\Omega,c_1} K^2$ and
$\sup_{B_1}|W_f|\le C e^{C_{\Omega,c_1} K}$ by \eqref{moser}.

Use \eqref{twocuts} for $W_f$ with target $t$. By \eqref{radbound}
and Proposition~\ref{pole}, one can fix $\rho>0$ with $2\rho<1/4$
and an open disk $O$ compactly contained in the upper half of
$\rho<r<2\rho$ such that $\inf_O\phi\ge\sup_{T_1}\phi+2$ for every
$t$ and admissible $\tau$. For $t<\rho/4$ the cutoff is one on $O$.
The fixed observation just proved gives
$\int_O|W_f|^2\ge e^{-C_{\Omega,c_1} K}$. Indeed the images of $O$ in
physical coordinates contain balls from a finite list as $x$ varies
over compact intervals, by interior conformality and compactness.
The Jacobians there are uniformly bounded above. Thus
\[
 \mathcal A\ge c\tau^3 e^{2\tau(\sup_{T_1}\phi+2)-C_{\Omega,c_1} K},
 \qquad
 \mathcal R_1\le C(1+K)^{C_{\Omega,c_1}} e^{2\tau\sup_{T_1}\phi+C_{\Omega,c_1} K}.
\]
By the lower bound on $s$ and $A>2/(1-\delta)$ one has
$\eta t/4\ge\tau^{-A}$ for $\tau=C_1 K$ with $C_1$ large enough
depending also on $c_1$. With $\tau=C_1 K$ for a large fixed $C_1$, the outer error is at most
$\mathcal A/2$. The last step of \eqref{twocuts} now gives the first
inequality in \eqref{start}, independently of $t$. Insert
\eqref{bridge} with parameter $C_2K$ into this inequality, taking
$C_2$ large enough to absorb the term containing $H(x,s)$. This proves
the second inequality. On compact interior sets the fixed-radius
supremum ratios needed below are also bounded by $e^{C_{\Omega,c_1} K}$,
by fixed observation and the interior mean-value estimate.

\section{The exit path for Neumann and Robin data}\label{rpath}
The initialized ratio \eqref{start} controls the first step.
The remaining comparisons will be at a single fixed scale ratio.
At the last scale we allow the boundary coefficient to be arbitrarily
large even when the area potential tends to zero.

\subsection{Choosing the path}
Here $M$ denotes the subdivision factor of Lemma~\ref{lem:horizontal}.
For $x$ and $s$ as in Section~\ref{init}, use the notation $H,m,N$
there. We first prove the comparison, for sufficiently large $M$
and $|x'-x|\le s/4$,
\begin{equation}\label{iteration}
 H(x',s/M)\le
 e^{C_2\tau}m(x',s/M)+e^{-c_2\tau\log M}H(x,s),
 \qquad \tau\ge C_M(1+Ks^{1-\delta}).
\end{equation}
Here $C_2,c_2$ are independent of $M$. Normalize at $x'$ on scale
$s/2$ and apply \eqref{rcompare} at relative radius $2/M$. The extra
condition $\eta/(2M)\ge\tau^{-A}$ is enforced by increasing $C_M$.
The large disk lies in $B_s(x)$, and the first term on the right
is $e^{C_\eta\tau}H(x',\eta s/M)$. Use \eqref{bridge} there
with parameter $L\tau$, where $L$ is a fixed number large enough
to absorb the resulting multiple of $H(x',s/M)$ on the left.
The threshold is sufficient by \eqref{bridge}. Increase the fixed
coefficient $C_2$ and decrease $c_2$ to obtain \eqref{iteration}.
The constants in \eqref{bridge} and $\eta$ are fixed before $M$.

Start with a point $z_0$ satisfying the distance hypothesis of Theorem~\ref{depth}\,(2) in a sufficiently thin boundary
collar. Write $F^{-1}(z_0)=x_0+ih$ in a smaller chart and take
$s_0=2h$. By \eqref{geo} and the hypothesis on $z_0$, we have
$s_0\ge c_1 K^{-1/(1-\delta)}$. By compactness and continuity up to the boundary one can
fix the collar so that \eqref{start} applies there and shifts of at
most $s_0/2$ still leave the required space in the larger chart. Put
$s_j=s_0M^{-j}$, $p_j=p(x_j,s_j)$, $z_j=F(p_j)$,
$\delta_j=s_j|F'(p_j)|$ and
$(H_j,m_j,N_j)=(H,m,N)(x_j,s_j)$.
Choose successive $x_{j+1}$ by Lemma~\ref{lem:horizontal}, with
$H=H_j$. The total drift is less than $s_0/2$,
so the smaller charts suffice. We get
\[
 L_j=\log(H_j/m_{j+1})\le C_1 N_j+C_M(1+Ks_j^{1-\delta}).
\]
Indeed $\widehat m(x,s)=m(x,s)$ and $\delta_j\le Cs_j^{1-\delta}$.

Thus \eqref{startstep} holds with $b_j=1+K s_j^{1-\delta}$
and \eqref{iteration} gives \eqref{boundstep}. By
Lemma~\ref{shrink} we can fix $M$ independently of $\sigma$ and
$\lambda$ to get
\[
 N_{j+1}\le\tfrac12 N_j+C'_M(1+K s_j^{1-\delta}) .
\]

Once $K s_j^{1-\delta}\le1$, each subsequent step satisfies
$N_{j+1}\le N_j/2+2C'_M$. The first such index is $O(\log(eK))$
and $N_j\le C K$ up to it by the same recursion. Continuing for
another $O(\log(eK))$ steps gives $N_j\le N_*:=4C'_M+1$, a bound
preserved thereafter. Now stop at an index $J$ with this property
and $K s_J^{1-\delta}$ so small that Lemma~\ref{terminal} below
applies with this fixed $N_*$, $\Lambda=\lambda A_0^2s_J^{2-2\delta}$
and the coefficient before reflection $\sigma A_0s_J^{1-\delta}$.
Only a bounded number of further steps is needed. In particular
$J\le C\log(eK)$. Sum the recursion over $0\le j<J$ and move
half the sum of the $N_j$ to the left to obtain

\[
  \sum_{j=0}^J N_j\le 2N_0+2C'_M
       \left(J+\frac{K s_0^{1-\delta}}{1-M^{-(1-\delta)}}\right).
\]
This also holds if $J=0$. Since $J\le C\log(eK)$, \eqref{start}
and $\delta_j\le C s_j^{1-\delta}$ yield
\begin{equation}\label{rsumcost}
             \sum_{j=0}^J(1+N_j+K\delta_j)\le C_{\Omega,c} K .
\end{equation}

On the compact subsets required in Lemma~\ref{commoncost},
take $H^{\rm int}_j=H_j$. Here $\widehat m_j=m_j$, so the
hypothesis is automatic. Equations \eqref{eq:stepcost} and
\eqref{rsumcost} give a path of cost $C_{\Omega,c}K$ to $z_J$.

\subsection{The last half-disk}

\begin{lemma}[Exit from the last half-disk]\label{terminal}
Fix $N_*<\infty$ and the chart bounds in \eqref{flat}. Write
$V=|D|^2$ with $F'=D$. Put $\varrho=|F_b'|$.
There exist $\eta_*>0$ and $C_*<\infty$ depending only on these
bounds and $N_*$ with the following property. Let $W$ be a real weak
solution on $B_1^+$, including the diameter, with
\[
 \Delta W+\Lambda VW=0,\qquad W_y=\alpha\varrho W\quad(y=0),
 \qquad 0\le\Lambda\le\eta_*,\quad \alpha\ge0 .
\]
Here $\alpha=\kappa/2$ denotes the coefficient before even reflection in \eqref{lineop}.
Suppose $|W|\le1$ and $\sup_{B_{1/64}(i/2)}|W|\ge e^{-N_*}$.
There is a continuous path from $i/2$ to a point of the real interval
$(-1/2,1/2)\subset\R$, staying in $B_1^+$ except at this endpoint
and meeting at most $C_*$ distinct interior zeros.
\end{lemma}

\begin{proof}
Otherwise take a sequence indexed by $j$ with
$\Lambda_j\to0$ for which every such path meets
more than $j$ zeros. Reflect $W_j$ and $V_j$ evenly. By
\eqref{chartint} and \eqref{lineint} the $L^p(B_1)$ norms of $V_j$
and $L^{q_b}(-1,1)$ norms of $\varrho_j$ are bounded for fixed
$1<p<2$ and $q_b>1$, decreasing $p$ if necessary. Testing with
a squared cutoff times $W_j$ and dropping the nonnegative Robin
term gives uniform $H^1$ bounds on smaller disks, since $|W_j|\le1$.
Pass to a weak $H^1$ and strong $L^2$ limit $W_0$ there.
In the open upper half-disk convergence is smooth on compact sets
by interior estimates and the local derivative bounds for $D_j$
from Cauchy's formula. Thus $W_0$ is harmonic there and is nonzero
by the lower bound near $i/2$.

It suffices to find, along a subsequence, a fixed vertical segment
from the diameter to an interior point $z_1$ with $W_0(z_1)\ne0$
and no zeros of $W_j$ on the segment above the diameter.
Indeed the straight segment from $i/2$ to $z_1$ lies in the open
half-disk. The restriction of $W_0$ to it is real analytic and
nonzero at one end. Its finitely many zeros have finite order.
Near each zero of order $l$, the $l$-th derivative along the
segment stays nonzero for large $j$. Rolle's theorem bounds the
number of zeros there by $l$, and uniform convergence excludes
zeros on the remaining compact set.

\subhd{Control of the negative part}
For either common choice of sign of the functions, set
$U_j=(W_j)_-$. The even equation gives in distributions
\[
 \Delta U_j\ge -\Lambda_j V_j .
\]
Indeed approximate the negative part by smooth convex functions
with derivative in $[-1,0]$ vanishing on $[0,\infty)$. The line
term has nonnegative sign and the gradient square term is also
nonnegative. Testing the weak equation with the derivative of the
approximation times a nonnegative test function justifies the
calculation. Let $G$ denote the Dirichlet Green operator for
$-\Delta$ in $B_1$. We have $\|G V_j\|_\infty\le C$ by the
logarithmic kernel bound. Applying the submean inequality to
$U_j-\Lambda_j G V_j$ yields, for $B_{4r}(x_0)\subset B_1$,
\begin{equation}\label{terminalnegative}
 \sup_{B_{2r}(x_0)\cap\Hp} U_j
 \le C r^{-1}\|U_j\|_{L^2(B_{4r}(x_0))}+C\Lambda_j .
\end{equation}

\subhd{A barrier for the area potential}
Put $h_j=1+2\Lambda_j G V_j$. For large $j$,
\[
 1\le h_j\le2,\qquad (\Delta+\Lambda_j V_j)h_j\le0 .
\]
Evenness gives zero normal derivative on the diameter in the weak
sense. For some $0<a<1$, uniformly on $B_{3/4}^+$,
\[
                  |\nabla h_j(x+iy)|\le C y^{-a}.
\]
In fact the gradient of the Green kernel there is bounded by
$C/|z-w|$. On $|z-w|<y/2$ use $V_j(w)\le C y^{-2\delta}$,
obtaining $C y^{1-2\delta}$. The remaining integral is bounded by
$C y^{1-2/p}$ by H\"older's inequality. Choose
$\max\{2\delta-1,2/p-1,0\}<a<1$.

For $|x_0|<1/4$ and $0<r<1/8$ use coordinates
$t=(x-x_0)/r$, $s=y/r$ on the rectangle $Q$ given by
$|t|<1$, $0<s<1$. With $A>0$ to be chosen, set
\[
              b_j=A\big(s+L s^{2-a}-t^2 h_j\big).
\]
A fixed sufficiently large $L$ gives
\[
 \frac{r^2}{A}(\Delta+\Lambda_j V_j)b_j
 \ge L(2-a)(1-a)s^{-a}-2h_j-4r|t|\,|\partial_x h_j|\ge0 .
\]
The bottom trace is nonpositive and the inward derivative is $A/r$.
Thus $\partial_\nu b_j+\alpha_j\varrho_j b_j\le0$ there.
These inequalities hold weakly up to the bottom by the weak
Neumann identity for $h_j$ and the integrability of $s^{-a}$.
Choose $0<\theta<1$ so that $\theta+L\theta^{2-a}<1/2$.
On the two sides for $s\le\theta$ we have $b_j\le-A/2$,
and everywhere $b_j\le A(1+L)$.

We claim that, after fixing the sign, one can choose $x_0,r,A$
independently of $j$ such that
\[
 W_0>2A(1+L)\quad\hbox{on }\overline Q\cap\{s\ge\theta\},
 \qquad \limsup_j\sup_Q U_j<A/2 .
\]
If the trace of $W_0$ vanishes on $(-1/4,1/4)$, odd harmonic
reflection gives a smooth extension of its upper restriction.
Its normal derivative cannot vanish throughout this interval.
At a point $x_0$ where the inward derivative is positive after a
sign change, choose $r$ small enough that $W_0\ge c y$ in
$B_{4r}^+(x_0)$. The claim follows from \eqref{terminalnegative},
strong $L^2$ convergence and a small fixed $A$.

Otherwise take a Lebesgue point $x_0$ of the trace in this interval
with value $c>0$ after a sign change. Then
\[
 r^{-2}\int_{B_{4r}(x_0)}|W_0-c|^2=o(1)\qquad(r\downarrow0).
\]
Indeed vertical integration bounds the left side by a constant
times the mean squared trace difference on $(x_0-4r,x_0+4r)$
plus $C\int_{B_{6r}(x_0)}|\nabla W_0|^2$. Both tend to zero
since the trace is bounded. The interior mean-value estimate gives
$W_0\ge c/2$ on the indicated upper part of $\overline Q$ for
small $r$. Fix $A<c/(4(1+L))$. By \eqref{terminalnegative} and
strong $L^2$ convergence, decreasing $r$ further gives the second
inequality of the claim.

Consequently $b_j\le W_j$ on the top and sides for large $j$.
Test the difference of the weak inequalities with
$v=(b_j-W_j)_+$, which has zero trace on those three edges.
Extend $v$ by zero across the three artificial sides. It is an
admissible $H^1$ test by density, since $V_j\in L^p$,
$\varrho_j\in L^{q_b}$ and the planar Sobolev and trace embeddings
hold for every finite exponent. This approximation is for each
fixed $j$. The coefficient $\alpha_j$ will enter only on the
favorable side of the inequality. Thus
\[
 \int_Q|\nabla v|^2+\alpha_j\int_{\partial Q\cap\R}\varrho_j v^2
 \le \Lambda_j\int_Q V_j v^2
 \le C_Q\Lambda_j\int_Q|\nabla v|^2
\]
by H\"older, Sobolev and Poincar\'e. Here $Q$ and $C_Q$ are fixed before sending $j$ to infinity. Hence $v=0$ for large $j$.
At $t=0$ the barrier is strictly positive for $s>0$.
Taking $z_1=x_0+ir$ now gives the required segment and a contradiction.
\end{proof}

\begin{proof}[Conclusion of Theorem~\ref{depth}\,(2)]
Apply the lemma to $W(x_J+s_J z)/H_J$ and use the chart to map
the path back. The real endpoint lies on the actual boundary, and
\eqref{rsumcost} bounds the total number of zeros by $C_{\Omega,c} K$.

If the prescribed starting point belongs to the remaining
compact interior set, first connect it to one fixed point in a
smaller collar by finitely many interior balls of fixed radii.
A finite cover of the compact set and connectedness give uniform
choices. Fixed observation and Lemma~\ref{segments} bound the
cost by $C_{\Omega,c} K$. The collar point is fixed, so the initial
comparison applies there as well. The fixed collar point satisfies the distance
hypothesis upon decreasing $c$. This proves the second assertion,
with the weighted estimate of Proposition~\ref{pole} proved in Sections~\ref{sec:half}--\ref{phase}.
\end{proof}

\section{An affine-weight estimate at the boundary}\label{sec:half}
The following half-plane estimate is the only place where the
positive line density must be treated at full strength. The sector
bound controls the Hilbert transform with precisely that density.
The resulting constant survives arbitrary multiplication of the
density by a positive number.

For $P\ge1$ put
\[
 \|V\|_{H^1_P(U)}^2=\int_U(|\nabla V|^2+P^2|V|^2),\qquad
 \|v\|_{H^{\pm1/2}_P(\R)}^2
 =\int_\R(P+|\xi|)^{\pm1}|\widehat v(\xi)|^2\,d\xi.
\]
The Fourier transform is unitary and takes $\partial_x$ to $i\xi$.
The Hilbert transform $\mathcal H$ has symbol $-i\operatorname{sgn}\xi$.

\begin{lemma}[Affine weight on a strip]\label{affine}
Let $\beta=\sigma |D_b|$, where $\sigma\ge0$, $D$ is holomorphic
and nonvanishing in $\Hp$, $|\arg D|\le\theta_*<\pi/2$, and $D_b$
is its almost everywhere boundary value. Let $\varphi=px+by$,
$p\in\R$, $0<c_*\le b\le C_*$ and $P=1+|p|$. Suppose
$w\in H^1(\Hp)$ is real and compactly supported in $\overline\Hp$.
Set $V=e^\varphi w$. Assume that for every real
$\psi\in C_c^\infty(\overline\Hp)$,
\begin{equation}\label{affweak}
 -\int_\Hp \nabla w\cdot\nabla\psi-\int_\R\beta w\psi
 =\int_\Hp G e^{-\varphi}\psi+\mathcal F(e^{-\varphi}\psi)
\end{equation}
with $G\in L^2(\Hp)$ and $\mathcal F\in (H^1(\Hp))^*$.
For every fixed $A>0$,
\begin{equation}\label{affbound}
 \|V\|_{H^1_P(\R\times(0,A))}
 \le C_A\big(\|G\|_2+P\|\mathcal F\|_{(H^1(\Hp))^*}\big).
\end{equation}
The constant depends only on $A,c_*,C_*,\theta_*$. It is uniform
in $\sigma$, $p$ and the size of the support.
\end{lemma}

With $\mathcal F=0$ the equation is $e^\varphi\Delta w=G$ with
$w_y=\beta w$ at $y=0$. The functional can include a source on
the line, since the test space allows arbitrary traces. If the
error in \eqref{affweak} is instead written as
$\int_\Hp e^{-\varphi}(f_0\psi-f_1\partial_x\psi-f_2\partial_y\psi)$,
then $\|\mathcal F\|\le CP\sum_{j=0}^2\|f_j\|_2$ by the product rule.
Thus $C_A P^2\sum_{j=0}^2\|f_j\|_2$ suffices for this error.

\begin{proof}
\subhd{A weighted Hilbert transform bound}
For some $q>1$ we have $\re(D^q)\ge c|D|^q$ by the sector
hypothesis. In particular $D_b\in L^q_{\rm loc}$ by mapping to
the disk and applying Fatou's lemma to circle averages of this
positive harmonic function. For real compactly supported
$v\in H^{1/2}(\R)$ one has
\begin{equation}\label{affhilbert}
 \int_\R\beta|\mathcal H v|^2\le C_{\theta_*}\int_\R\beta v^2 .
\end{equation}
For smooth $v$ the Cauchy integral
$(\pi i)^{-1}\int_\R v(t)/(t-z)\,dt$ is holomorphic in $\Hp$,
has trace $v+i\mathcal H v$ and is $O(1/|z|)$ at infinity.
For $\epsilon>0$ put $D_\epsilon=D/(1+\epsilon D)$, bounded and
in the same sector. Integrate $D_\epsilon$ times the square of the
Cauchy integral over a horizontal line, closing the contour upwards.
Passing to the boundary by dominated convergence gives
\[
 \int_\R (D_\epsilon)_b(v+i\mathcal H v)^2=0 .
\]
Take real parts and use $|\im D_\epsilon|\le
(\tan\theta_*)\re D_\epsilon$ and Cauchy's inequality. This proves
\eqref{affhilbert} with $|(D_\epsilon)_b|$ in place of $|D_b|$.
Now $|(D_\epsilon)_b|\le |D_b|$, so Fatou's lemma gives the result.
Approximate $v$ in $H^{1/2}$ by smooth functions with support in a
common compact set. The embedding into every finite $L^r$, $r\ge2$,
gives convergence on the right by H\"older. On the left use almost
everywhere convergence along a subsequence by the unweighted $L^2$
bound for $\mathcal H$.

\subhd{A boundary equation}
By the Riesz representation theorem write
\[
 \mathcal F(\eta)=\int_\Hp (f_0\eta-f_1\partial_x\eta-f_2\partial_y\eta),
 \qquad \sum_{j=0}^2\|f_j\|_2\le \sqrt3\|\mathcal F\| .
\]
Set $v=V(\cdot,0)$, $k=|\xi|$ and $\zeta_\xi=k+ip\operatorname{sgn}\xi$,
ignoring the null set $\xi=0$. Then $\zeta_\xi^2=-(i\xi-p)^2$.
After Fourier transformation in $x$ set
\[
 R=(\partial_y-b+\zeta_\xi)\widehat V-\widehat f_2,\qquad
 J=\widehat G+\widehat f_0+i\xi\widehat f_1+(b+\zeta_\xi)\widehat f_2.
\]
The weak formulation gives
\begin{equation}\label{affODE}
 (\partial_y-b-\zeta_\xi)R=J,\qquad
 R(\xi,0)=\zeta_\xi\widehat v(\xi)+\widehat{\beta v}(\xi).
\end{equation}
Indeed insert $\psi=e^\varphi\eta$ in \eqref{affweak}. The interior
operator becomes $(\partial_y-b)^2+(\partial_x-p)^2$ on $V$
with source $G+f_0+\partial_xf_1+\partial_y f_2$. The boundary
flux is $(\partial_y-b)V-f_2=\beta v$ in the weak sense. More
explicitly, extend $R$ and $J$ by zero to $y<0$. Testing across
$y=0$ yields $(\partial_y-b-\zeta_\xi)R
=J+(\zeta_\xi\widehat v+\widehat{\beta v})\delta_0$.
One can first restrict to bounded frequency intervals, where
the interior equation gives an $L^2$ normal derivative of $R$.
This justifies the trace without any trace assumption on $f_2$.

The unique $L^2(0,\infty)$ solution for almost every $\xi$ is
\[
 R(\xi,y)=-\int_y^\infty e^{-(b+\zeta_\xi)(t-y)}J(\xi,t)\,dt .
\]
Let $r$ be the inverse Fourier transform of $R(\cdot,0)$ and put
$M=\|G\|_2+P\sum_{j=0}^2\|f_j\|_2$. By Cauchy--Schwarz,
\[
 \|r\|_{H^{-1/2}_P}^2\le
 \int_\R \frac{\|J(\xi,\cdot)\|_{L^2(0,\infty)}^2}
 {2(P+k)(b+k)}\,d\xi\le C P^{-1}M^2 .
\]
In real variables $r=|\partial_x|v-p\mathcal H v+\beta v$,
where $|\partial_x|$ has symbol $|\xi|$. Pairing with $v$ gives
\[
 \int_\R k|\widehat v|^2+\int_\R\beta v^2\le
 \|r\|_{H^{-1/2}_P}\|v\|_{H^{1/2}_P}.
\]
Pairing with $\mathcal H v$, skew symmetry and \eqref{affhilbert}
imply
\[
 |p|\|v\|_2^2\le \|r\|_{H^{-1/2}_P}\|v\|_{H^{1/2}_P}
              +C_{\theta_*}\int_\R\beta v^2 .
\]
These pairings are legitimate since $\beta v$ is compactly
supported and locally in some $L^{1+\epsilon}$.
If $|p|\ge1$ this proves
\begin{equation}\label{afftrace}
 \|v\|_{H^{1/2}_P}\le C P^{-1/2}M .
\end{equation}
For $|p|<1$ the first pairing controls the frequencies $k\ge b/2$
up to a factor depending on $c_*$. At $k<b/2$ also $b-k>0$, so
\[
 \widehat v(\xi)=-\int_0^\infty e^{-(b-\zeta_\xi)t}
                      (R(\xi,t)+\widehat f_2(\xi,t))\,dt .
\]
Here $\|R(\xi,\cdot)\|_2\le (b+k)^{-1}\|J(\xi,\cdot)\|_2$.
Thus the low frequency contribution to $\|v\|_{H^{1/2}_P}^2$
is at most $CM^2$. Combining with the first pairing and using
$1\le P<2$ proves \eqref{afftrace} in this case as well.

\subhd{The strip}
Solving the other factor from its trace and inserting the formula
for $R$ gives
\begin{align*}
 \widehat V(\xi,y)
 &=e^{(b-\zeta_\xi)y}\widehat v(\xi)
    +\int_0^y e^{(b-\zeta_\xi)(y-t)}\widehat f_2(\xi,t)\,dt
    -\int_0^\infty K_{\zeta_\xi}(y,t)J(\xi,t)\,dt,\\
 K_{\zeta_\xi}(y,t)
 &=e^{b(y-t)}
 \frac{e^{-\zeta_\xi |y-t|}-e^{-\zeta_\xi(y+t)}}{2\zeta_\xi}.
\end{align*}
The first term contributes at most $C_A P^{1/2}\|v\|_{H^{1/2}_P}$
to the strip norm, since
$(P+k)^2\int_0^A e^{2(b-k)y}dy\le C_A P(P+k)$.
For $0<y<A$ and $t>0$ we have
\[
 (P+k)|K_{\zeta_\xi}(y,t)|+|\partial_y K_{\zeta_\xi}(y,t)|
 \le C_A e^{-(b+k)|y-t|}.
\]
Indeed $e^{b(y-t)}\le e^{2C_*A} e^{-b|y-t|}$. For
$|\zeta_\xi|\ge1$ use $P+k\le C|\zeta_\xi|$. Otherwise use
$(1-e^{-2\zeta_\xi\min(y,t)})/(2\zeta_\xi)
=\int_0^{\min(y,t)}e^{-2\zeta_\xi s}\,ds$. The kernel is continuous
at $y=t$, so its first derivative has no point mass there.
Young's inequality bounds the last term in the strip norm by
$C_A\|(b+k)^{-1}J\|_{L^2_{\xi,t}}\le C_A M$.
The middle term is bounded in the same norm by
$C_A\|(1+(P+k)/(b+k))\widehat f_2\|_2\le C_A M$,
including the endpoint term upon differentiation.
Together with \eqref{afftrace} this proves \eqref{affbound}.
\end{proof}

\section{Proof of the uniform Robin Carleman estimate}\label{phase}
We prove Proposition~\ref{pole} on the upper half-disk.
The sector bound for $D$ is global. Constants may depend on
the sector and the fixed exponent $A$ of the proposition.

\subsection{Holomorphic smoothing}
For the pole take $m=r^{-1}$, $M=(-iz)^{-1}$ and
$\phi_*=\Psi_s(r)+\eta_0 r^{1/2}$. For observation take $m=M=1$
and $\phi_*=y+y^2-x^2/8$. Write $b_0=\Delta\phi_*$.
Fix $0<\alpha<1/(4A+4)$ and a small constant $c_0>0$. Define
\[
 B=D+D^{1/3}M^{2/3}+c_0 M^{1-\alpha}.
\]
Principal branches are used. Each argument has modulus at most
$\theta_*<\pi/2$, since the middle angle is at most $\beta/3+\pi/3$.
Consequently
\begin{equation}\label{major}
 |B|\asymp d+d^{1/3}m^{2/3}+c_0 m^{1-\alpha},\qquad
 d/|B|\le C\min(1,(|B|/m)^2).
\end{equation}
The norm exponent in Appendix~\ref{sec:gaugesolve} is chosen
independently of this angle.

Let $R\gg1$ be fixed later, take $\tau\gg R$, and define
\begin{equation}\label{smooth}
 \eta=z+\frac{iR}{\tau B(\eta)},\qquad D_0(z)=B(\eta(z)),\qquad
 b_1=|D_0|,\quad p=m+b_1,\quad t=\tau y b_1.
\end{equation}
For any holomorphic $J$ in this sector, Schwarz--Pick applied
to $J^{1/\gamma}$ with $\gamma=2\theta_*/\pi<1$ gives
\[
 y|J'|\le\gamma |J|\cos(\arg J/\gamma)\le\gamma\re J .
\]
For fixed $z\in\Hp$ the map on the right of \eqref{smooth} preserves
$\{\im w\ge y,\ |w|\le C_z\}$ for sufficiently large $C_z$, by
\eqref{major}. Brouwer's theorem gives a fixed point. There the
modulus of the derivative is at most $\gamma(\im\eta-y)/\im\eta$,
by taking $J=1/B$. The Schwarz lemma after conjugation gives uniqueness.
The implicit function theorem gives holomorphy and $|\eta'|\le(1-\gamma)^{-1}$.

Define $l=l(x)$ by $\tau l|B(x+il)|=R$. The logarithmic derivative
of $v|B(x+iv)|$ with respect to $v$ lies between $1-\gamma$ and
$1+\gamma$, so $l$ is well defined. Write $h=\im\eta$.
Then $|\eta-z|\le C(h-y)$ and $(h-y)|B(x+ih)|\asymp R/\tau$ by
horizontal comparison. If $h\ge2y$ the latter relation gives
$h\asymp l$, and otherwise $h\asymp y$ and $l\le Ch$. Thus
\begin{equation}\label{slopes}
 h\asymp y+l(x),\qquad b_1(z)\asymp |B(x+i(y+l(x)))|,
 \qquad |D_0'|\le C b_1/(y+l(x)).
\end{equation}
These bounds give analytic extension locally across each real $x$.
Indeed the fixed points stay in a compact subset of the half-plane
near $x$ and the uniqueness and derivative arguments apply at $y=0$.
Implicit differentiation shows $|l'|\le C$. On $|x'-x|\le c l(x)$
for a sufficiently small fixed $c$ both $l$ and $b_1(x')$ are comparable
to their values at $x$. Also $1-\gamma\le y\partial_y\log t\le1+\gamma$.

On $B_1^+$ we have
$b_1\le C(\epsilon_0+\epsilon_0^{1/3}+c_0)y^{-\gamma'}$
for some $\gamma'<1$ by \eqref{slopes}, \eqref{major} and
\eqref{flat}, since $y+l\le 2$ there for large $\tau$.
Let $G'=D_0$, $G(0)=0$. Set $\phi_0=\phi_*+\im G$. Then
\begin{equation}\label{gradbase}
 |\nabla\phi_0|\asymp p,\qquad b_0\le C m^2,\qquad
 |\nabla\log b_0|\le C m .
\end{equation}
For observation use $(\phi_0)_y\ge 1+b_1\cos\theta_*$. For the pole
$\nabla\phi_*$ has size comparable to $m$ by \eqref{radbound}.
On $y/r$ small it is nearly horizontal, whereas $\nabla\im G$ has
vertical component at least $b_1\cos\theta_*$. On the complementary cone
$b_1$ is a small fraction of $m$. We take $c_0$ and $\epsilon_0$
sufficiently small once and for all before choosing $R$.

\subsection{Correction in the interior}
Put
\[
 a=\Lambda/\tau^2,\qquad E=\frac{\tau b_1}{1+t^2},\qquad
 b=b_0+\varepsilon b_1 E .
\]
Take $0<\varepsilon<1$ small independently of $R$. Take a smooth
$0\le\theta(t)\le1$ equal to zero for $t\le1$ and to one for $t\ge2$.
We construct $\phi=\phi_0+\Phi$ in $B_{3/4}^+$, with
\begin{align}
 P&=\nabla\phi,\qquad
 U=\theta(t)\left(\sqrt{1+a d^2/|P|^2}-1\right)P,\qquad Q=P+U,\label{pu}\\
 \diver Q&=b,\qquad
 |\nabla\Phi|+y|\nabla^2\Phi|+y^2|\nabla^3\Phi|
 \le (C\varepsilon+C_R a)b_1 .\label{newphi}
\end{align}
Here $C$ is independent of $R$ and $C_R$ may depend on it. We take
$C_R a$ sufficiently small after fixing $R$, so $|P|\asymp |Q|\asymp p$.

Represent a vector by $v_2+i v_1$. Write $P$ in this representation
as $2i\partial\phi_0+D_0 H$ and solve
\[
 \bar\partial H=\frac{i\xi}{2D_0}
             \left(\varepsilon b_1 E-\diver U\right)
\]
with a radial cutoff $\xi$ equal to one on $B_{3/4}$ and zero off
$B_{7/8}$, extending by zero on the right outside that set.
Use the spaces $X,Y,Z$ of Appendix~\ref{sec:gaugesolve},
with further fixed cutoffs outside the patch when required.

The logarithmic derivatives of $D_0$ and $D$ have uniformly bounded
$Y$ norms locally up to the line. Indeed, for $J=D_0,D$ the argument
is bounded harmonic with $|\nabla\arg J|=|J'/J|$. Test
$\Delta(\arg J)^2=2|J'/J|^2$ against $(y-\delta')_+$ times a cutoff
on a doubled box and let $\delta'\downarrow0$. The total variation of
the Laplacian of the test is $O(|I|)$ on a box over $I$. The local
scaled derivative bounds follow by holomorphy. Thus
$D_0/b_1,b_1/p,m/p$ and $\nabla\phi_0/p$ have bounded $X$ norms.
For example the derivative of $b_1/p$ is
$(b_1m/p^2)\nabla\log(b_1/m)$, and $y/r^2$ is Carleson by integration
on boxes adjacent to zero and direct comparison on the others.
Use \eqref{radbound} for the other radial factors. Moreover $E$ is
bounded in $Z$ since $yE\le1$ and
$\int E\,dy\le(1-\gamma)^{-1}\int_0^\infty (1+t^2)^{-1}dt$ on each
vertical line. Scaled derivatives follow by differentiating $t$,
using $y|\nabla t|\le Ct$ and its higher analogues. This also bounds
$\theta$ in $X$, since $y|\nabla\theta|^2\le CE$.

Where $t\ge1/2$ we have $y\ge c_R l(x)$ by \eqref{slopes}.
Consequently $|D/D_0|\le C_R$ there. Multiplication by a smooth cutoff
in $t$ equal to one for $t\ge1$ and zero for $t\le1/2$ gives an
$X$ bound $C_R$ for the ratio by the preceding logarithmic derivative
estimates and Cauchy estimates. This is the only ratio needed in $U$.
On a small fixed $X$ ball for $H$, each component of $U/D_0$ thus has
$X$ norm at most $C_Ra$, and differences cost $C_Ra\|H_1-H_2\|_X$.
This follows by rationalizing the square root in \eqref{pu} and using
smooth composition on $|P/p|\ge c$. Use
\[
 \frac{\xi}{D_0}\diver U
 =\diver(\xi U/D_0)-\nabla\xi\cdot U/D_0
    +\xi\frac{U_1+iU_2}{D_0}\frac{D_0'}{D_0}.
\]
The last coefficient is holomorphic near the multiplier. The curvature
term uses $b_1/D_0$ in $X$ and $E$ in $Z$. Lemma~\ref{lem:gaugesolve}
now solves the equation at zero with norm $C\varepsilon+C_Ra$, and
solves differences of right sides with the indicated Lipschitz bound.
Add solutions of consecutive differences starting at zero. For small
$C_R a$ the increments decay geometrically, giving the desired $H$.
Since $2\bar\partial(v_2+i v_1)$ has real part $\partial_x v_2-\partial_y v_1$
and imaginary part $\diver v$, the field represented by $D_0H$ is a
gradient on the half-disk. This proves \eqref{newphi}. Normalize
$\Phi(0)=0$ and extend the phase evenly. Integration along the imaginary
radius and circular arcs, using $\gamma'<1$, proves the required phase
bounds in Proposition~\ref{pole}. Integration on small translated
half-disks gives continuity up to the line.

For clarity, the numerical tolerance $10^{-5}$ in the observation
case is fixed before the choice of a chart scale. On the unit
half-disk the estimate on $b_1$ integrates along the imaginary
radius and a circular arc with cost at most
$C(\epsilon_0+\epsilon_0^{1/3}+c_0)$ since $\gamma'<1$.
Choose $c_0,\epsilon_0$ to make $|\im G|\le 5\cdot10^{-6}$ there,
then take $\varepsilon$ and $C_Ra$ small enough that
$|\Phi|\le5\cdot10^{-6}$ on $B_{1/2}^+$. These choices apply
independently of the line coefficient.

All integrals in this section are over the upper half-plane or
subsets thereof. Set $S=e^{\tau\phi}\mathcal P w$, $f=e^{\tau\phi}w$,
and put
\[
 \omega=\tau b=\tau b_0+\varepsilon\frac{(\tau b_1)^2}{1+t^2},
 \qquad \mathcal D=|\nabla f|^2+\tau^2 p^2 f^2,\qquad
 \mathcal I=\int\omega\mathcal D,\quad
 \mathcal B_T=\int_{t\le 2T}(\tau b_1)^2\mathcal D.
\]
Take $T$ large, independently of $\varepsilon,R$.
Only points in the support of $w$ need be considered. For the pole
we have $r\ge\tau^{-A}$. On $t\le 2T$ we have
\begin{equation}\label{nearwall}
 y\le C_T/(\tau b_1(x)),\qquad
 b_1(z)\asymp b_1(x),\qquad
 \frac{m^2}{\tau b_1^2}\le C\tau^{-1+2A\alpha}.
\end{equation}
Indeed $t$ increases vertically and $b_1$ stays comparable up to a
small multiple of $l(x)$, where $t\gtrsim R\gg T$. In the pole case
$\tau l c_0(|x|+l)^{\alpha-1}\le CR$ by \eqref{major}.
If $l\ge |x|$ this forces $r\le C(R/\tau)^{1/\alpha}$, impossible
on the support for large $\tau$. Thus $|x|\asymp r$ and
$b_1\gtrsim r^{\alpha-1}$ there. For observation $b_1\gtrsim c_0$.
In particular $\omega\le C_T(\tau b_1)^2$ on this layer.

\subsection{Interior estimate}
We claim
\begin{equation}\label{bulkest}
 \mathcal I\le C_T(\|S\|_2^2+\mathcal B_T),
\end{equation}
where $C_T$ is independent of $\varepsilon$ and $R$ once $a$
is sufficiently small depending on them. In the notation
$v_c=v_1-iv_2$, $D_\pm=\partial_x\pm i\partial_y$, use
\[
 {\cal L}=D_+-\tau\overline{Q_c},\qquad
 {\cal M}=(\partial_x-i\tau Q_y,\partial_y+i\tau Q_x),\qquad
 h_0=D_- f-\tau Q_c f.
\]
For $h$ compactly supported in the open half-disk,
\[
 \|{\cal L}h\|_2^2={\cal E}(h):=\int|{\cal M}h|^2+\int\omega|h|^2 .
\]
This follows by expanding $({\cal M}_1+i{\cal M}_2)h$ and using
$[{\cal M}_1,{\cal M}_2]=i\tau\diver Q=i\tau b$. All uses below
are away from the line and allowed by local $H^2$ regularity.

Take $h=\chi(t)h_0$, where $\chi$ is zero on $t\le T$ and one on
$t\ge 2T$, with $|\chi'|\le C/T$. We have
$|\nabla\omega|\le C\omega/y$ and $|\nabla\chi|\le C/y$.
Expansion of $\int \omega\chi^2 |h_0|^2$ gives the two positive
squares and the cross term
\[
 \tau\int\omega\chi^2 b f^2+
 \tau\int Q\cdot\nabla(\omega\chi^2) f^2 .
\]
The part with $\nabla\omega$ is absorbed using $\tau yp\ge T$,
and the cutoff term is bounded by $C_T\mathcal B_T$. Hence
$\mathcal I\le C{\cal E}(h)+C_T\mathcal B_T$.
On $t>T$ we have $|Q|^2=|P|^2+a d^2$. The product rule gives
\[
 {\cal L}h=\chi(S-2\tau U\cdot\nabla f-\tau (D_+U_c)f)
                   +(D_+\chi)h_0 .
\]
The squared cutoff error is at most $C_T\mathcal B_T$.
Here $|U|+y|\nabla U|\le C_R a p$ since $d/b_1\le C_R$,
$y|\nabla Q|\le Cp$ and $y|\nabla P|\le Cp$.
Thus the squared error containing $D_+U_c$ costs
$C_R a^2\mathcal I/\varepsilon$, since
$\omega\ge c\varepsilon/y^2$ on $t\ge T$.

For the other term put $n=P/|P|$, $q=\tau |Q|$, $v=n\cdot\nabla f$.
In the direction $n$ the connection part of $\mathcal M$ vanishes.
Differentiate $n\cdot(\chi(\nabla f-qnf))=\chi(v-q f)$ along $n$.
Since $y|\nabla n|\le C$ and $y|\nabla q|\le C\tau p$ on the support,
\[
 |\chi(n\cdot\nabla v-qv)|
 \le |{\cal M}h|+C{\bf1}_{t>T} y^{-1}\mathcal D^{1/2}.
\]
In the squared integral on the left, the cross term is
$\int\diver(\chi^2 q n)v^2$, whose modulus is at most
$\tfrac12\int\chi^2q^2v^2+C\int_{t>T}y^{-2}v^2$
by the same derivative bounds. Therefore
\[
 \int\chi^2\tau^2|U\cdot\nabla f|^2
 \le C_Ra^2({\cal E}(h)+\mathcal I/\varepsilon).
\]
Combining and absorbing by smallness of $C_Ra^2/\varepsilon$ proves
\eqref{bulkest}.

\subsection{Freezing the phase in the boundary layer}
Take $L=\varepsilon^{-3/4}$ with $\varepsilon$ sufficiently small
depending on $T$, and $R$ sufficiently large compared to $L^2$.
At a point $x_i$ in the projection of $\{t\le2T\}\cap\supp w$ put
\[
 b_i=b_1(x_i),\quad s_i=(\tau b_i)^{-1},\quad
 P_i=1+m(x_i)/b_i,\quad l_i=l(x_i)\asymp R s_i .
\]
Choose disjoint intervals of radius $L s_i/10$ whose fivefold
dilations cover this compact projection. The boxes
$Q_i=\{|x-x_i|<2L s_i,\ 0<y<2L s_i\}$ have bounded overlap,
uniformly in $L,R$. Indeed $s(x)=1/(\tau b_1(x))$ has derivative
bounded by $C/R$ by \eqref{slopes}, so overlapping boxes have
comparable sizes. The selection can be finite since the projection
is compact and the lengths have a positive lower bound at fixed
parameters. On $Q_i$ we have $b_1\asymp b_i$, $m\asymp m(x_i)$,
and $t\asymp y/s_i$ by \eqref{nearwall} and \eqref{slopes}.
In the pole case $l_i/|x_i|\le CR\tau^{-1+A\alpha}$.
Thus for large $\tau$ the boxes stay in $B_{3/4}$ and avoid the pole.

In coordinates $z=x_i+s_i(X+iY)$ write $\varphi_i$ for the affine
function with constant term $\tau\phi(x_i)$ and slopes
\[
 p_i=(\phi_0)_x(x_i)/b_i,\qquad b_i'=(\phi_0)_y(x_i)/(2b_i).
\]
Then $c\le b_i'\le C$, $1+|p_i|\asymp P_i$, using
\eqref{gradbase}, the sector and the lower bound $b_i\gtrsim c_0$
for observation. Taylor expansion of $\phi_0$ and integration of
\eqref{newphi} give
\[
 \big|\tau\phi(z)-\varphi_i(X,Y)-b_i'Y\big|
 \le C L^2(R^{-1}+\tau^{-1+2A\alpha})
                   +C L(\varepsilon+C_R a)\le 1.
\]
In fact the second derivatives of $\phi_*$ and $G$ are bounded by
$C m(x_i)^2$ and $C b_i/l_i$, respectively. Both gradients in the
scaled coordinates are bounded by $C P_i$. In particular
$e^{\varphi_i-\tau\phi}\le C e^{-cY}$, with two-sided comparability
on $Y\le C_T$. The factor of two in the normal slope provides this
exponential decay.

\subsection{The boundary estimate and absorption}
Take cutoffs $\psi_i(X,Y)$ equal to one on $|X|\le L,\ 0\le Y\le L$,
supported in $|X|<2L,\ 0\le Y<2L$ with first two derivatives of
order $O(L^{-1}), O(L^{-2})$, respectively, and $(\psi_i)_Y=0$
on the line. Apply Lemma~\ref{affine} to $\psi_i w$ in these
coordinates with the affine weight $\varphi_i$ (a constant term
only rescales the estimate). Use the boundary coefficient
$\kappa s_i\varrho(x_i+s_iX)/2$ on the whole line, coming from the
global chart. Only the area potential is included in the functional.
This is legitimate because the weak problem on the upper side has
$w_y=(\kappa/2)\varrho w$ in the weak flux convention of
\eqref{affweak}, by evenness. More explicitly, write $w_i=\psi_i w$ with the functions pulled
back by the displayed change of variables, and let $\zeta$ be an
$H^1(\Hp)$ test function. The data in \eqref{affweak} are
\begin{align*}
 G_i&=s_i^2 e^{\varphi_i-\tau\phi}\psi_i S
                 +e^{\varphi_i}[\Delta_{X,Y},\psi_i]w,\\
 \mathcal F_i(\zeta)
 &=-\int_\Hp \Lambda s_i^2 d^2 e^{\varphi_i} w_i\zeta .
\end{align*}
This follows by restricting the even distributional identity to
tests reflected from the upper side and using $(\psi_i)_Y=0$
on the line. Even extensions of the tests are locally $H^1$
and can be approximated in that norm. The error integrals converge
by \eqref{chartint}, \eqref{lineint}, and the finite-exponent
Sobolev and trace embeddings. This justification uses only
finiteness of the coefficient in each problem.

Write $d_i=|D(x_i+il_i)|$. Equations \eqref{slopes} and
\eqref{major} give $d_i/b_i\le C P_i^{-2}$. By \eqref{chartint},
changing variables on the boxes and using $l_i/s_i\asymp R$,
\[
 \|\Lambda s_i^2 d^2\|_{L^{p_0}(dX\,dY)}
 \le C_{R,L}\Lambda s_i^2 d_i^2\le C_{R,L}a P_i^{-4}.
\]
These norms are local to the scaled box. The finite-exponent
Sobolev embeddings there give
\[
 \|\mathcal F_i\|_{(H^1(\Hp))^*}
 \le C_{R,L}a P_i^{-4}
      \left(\int_{Q_i}\mathcal D\right)^{1/2}.
\]
Indeed the potential multiplies $e^{\varphi_i}\psi_i w$, whose
$H^1$ norm in the scaled variables is controlled by this last square
root, using the weight comparison and $s_i\tau p\asymp P_i$.
The extra factor $1+|p_i|$ in \eqref{affbound} is thus harmless.

The squared $L^2$ term of \eqref{affbound} is bounded by
\[
 C s_i^2\int_{Q_i}|S|^2+
 C L^{-2}\int_{Q_i}e^{-c y/s_i}\mathcal D .
\]
Indeed the scaled main source is $s_i^2 e^{\varphi_i-\tau\phi}\psi_i S$,
and the commutator uses one derivative of $w$ or a factor $L^{-2}w$.
On $|X|\le L$ and $t\le2T$ we have $Y\le C_T<L$.
In \eqref{affbound} use the fixed strip height $A=C_T$, chosen
independently of $L$. This keeps the commutator coefficient
uniform as $L$ increases.
There the squared strip norm controls $\int\mathcal D$ on the
corresponding physical set up to a factor $C_T$ by the reverse
weight comparison and the gradient bounds. Multiply by $s_i^{-2}$
and sum. Since $\omega\ge c\varepsilon s_i^{-2}/(1+(y/s_i)^2)$ on
$Q_i$, bounded overlap yields
\[
 \mathcal B_T\le C_T\|S\|_2^2+
 \left(\frac{C_T}{\varepsilon L^2}
       +C_{T,R,L,\varepsilon}a^2\right)\mathcal I .
\]
The first coefficient multiplying $\mathcal I$ is
$C_T\sqrt{\varepsilon}$. Thus after fixing
$T$ in \eqref{bulkest}, choose $\varepsilon$ sufficiently small, fix
$L$, take $R$ sufficiently large, then take
$\tau\ge C(1+\sqrt\Lambda)$ with $C$ sufficiently large.
All errors are absorbed. The bound $\mathcal I\le C\|S\|_2^2$
implies \eqref{wtd} because $\omega\ge\tau b_0$ and $p\ge m$.
Even reflection transfers the estimate to the entire disk. This
completes the proof of Proposition~\ref{pole}.

\subhd{Uniformity in the boundary parameter}
The sign in \eqref{pulled} allows the local estimate \eqref{local}
and the final comparison in Lemma~\ref{terminal} to discard a
nonnegative energy. In the weighted estimate, the boundary
multiplier is retained in the equation \eqref{affODE}.
Its two energy pairings use \eqref{affhilbert}, in which
multiplying the density by a constant multiplies both sides
by that same constant. After the geometric parameters have been fixed, the remaining
small coefficient in the final absorption is $a=\Lambda/\tau^2$. Thus neither the lower
threshold for $\tau$ nor the stopping index in
Section~\ref{rpath} requires an upper bound on $\sigma$.
This argument uses a constant nonnegative Robin coefficient.
It gives no uniform assertion for negative coefficients.

Consequently Theorem~\ref{depth}\,(2) holds with a common bound
for Neumann and Robin data. Together with the Dirichlet construction
in Section~\ref{comparison} and the reduction in Section~\ref{intro},
this proves Theorem~\ref{main}.

\section{Concluding remarks}\label{sec:scope}
The common conclusion is an order $\sqrt{k}$ bound for the deepest
strictly nested family, not for the number of nodal components or
for arbitrary sequences of crossings of a fixed curve. The
non-Dini example in Section~\ref{comparison} describes the reach
of the Dirichlet argument; the Lipschitz condition in the Neumann
and Robin estimates is used to control the sector of the conformal
derivative and the boundary density in \eqref{affhilbert}.
No claim is made here that these boundary regularity assumptions
are necessary or that the Neumann and Robin conclusion holds on
all continuous graph domains. Likewise, the argument is not a
statement about general signed or variable Robin coefficients.

The scale of the estimate is dimensionally consistent: a dilation
of the domain by a factor $r>0$ preserves the nesting depth, changes
$\lambda$ to $r^{-2}\lambda$ and changes a constant Robin coefficient
$\sigma$ to $r^{-1}\sigma$. Uniformity over all nonnegative constant
coefficients permits the same comparison under every dilation.
The disk calculation establishes sharpness of the exponent on a
fixed smooth domain, but determining sharp domain-dependent constants
and identifying the extremizing configurations remain separate questions.

\appendix
\section{A bounded solution of a first-order equation}\label{sec:gaugesolve}
Both phase constructions use the following estimate for an
inhomogeneous Cauchy--Riemann equation. The source includes
a divergence term. The solution must remain bounded under
iteration and its gradient must satisfy a Carleson measure bound.

Write $z=x+iy\in\mathbb H$, $dA=dx\,dy$,
$\partial=(\partial_x-i\partial_y)/2$ and
$\bar\partial=(\partial_x+i\partial_y)/2$.
For a positive measure $\mu$ set
\[
 T(I)=I\times(0,|I|),\qquad
 \|\mu\|_{\rm CM}=\sup_I\frac{\mu(T(I))}{|I|},
\]
where $I$ ranges over bounded intervals of positive length on the line.
Fix $0<{\beta_*}<1$. With $W_z f(w)=f(z+yw)$ and all the following
H\"older norms taken on $B_{1/4}(0)$, put
\begin{align*}
 \|f\|_X&=\sup_z\|W_z f\|_{C^{2,{\beta_*}}}
             +\|y|\nabla f|^2\,dA\|_{\rm CM}^{1/2},\\
 \|a\|_Y&=\sup_z y\|W_z a\|_{C^{1,{\beta_*}}}
             +\|y|a|^2\,dA\|_{\rm CM}^{1/2},\\
 \|g\|_Z&=\sup_z y\|W_z g\|_{C^{1,{\beta_*}}}
             +\||g|\,dA\|_{\rm CM}.
\end{align*}
For vectors we sum the component norms. These are complete norms,
as is seen by taking local limits and using Fatou's lemma in each
box. The product rule gives the algebra estimate for $X$ and
$\|fa\|_Y\le C\|f\|_X\|a\|_Y$, with the same estimate for $Z$.
Also $\|g\|_Y\le 2\|g\|_Z$.

\begin{lemma}[A bounded solution with Carleson control]\label{lem:gaugesolve}
Suppose
\[
  f=\operatorname{div} V+\sum_{j=1}^m U_j a_j+g,\qquad
  M=\|V\|_X+\sum_{j=1}^m\|U_j\|_X\|a_j\|_Y+\|g\|_Z<\infty ,
\]
where $V=(V_1,V_2)$ is complex valued, $\operatorname{div}V=
\partial_x V_1+\partial_y V_2$, and $U_j\bar\partial a_j=0$
in $\mathbb H$. Then there is a solution
\[
            \bar\partial h=f,\qquad \|h\|_X\le C_{\beta_*} M .
\]
In particular, a coefficient $a_j$ need only be holomorphic near
the support of $U_j$. It can be cut off elsewhere in computing its
$Y$ norm.
\end{lemma}

\begin{proof}
We first take $V,U_j,g$ compactly supported in the open half-plane.
All constants will be independent of these supports. By homogeneity
we may suppose $M=1$. The case $M=0$ is immediate. In particular
$\|f\|_Y\le C$.

\smallskip\noindent\textbf{Boundary functional.}
Let $p$ be rational with all poles in the open lower half-plane and
$p(z)=O(|z|^{-2})$ at infinity. We claim that
\begin{equation}\label{eq:gaugetest}
 \left|\int_{\mathbb H}p f\,dA\right|
       \le C\int_{\mathbb R}|p(s)|\,ds .
\end{equation}
For nonzero $p$ let $B$ be the finite Blaschke product of its zeros
in $\mathbb H$, counting multiplicities. Write $p=p_1p_2$ with
$p_1=\sqrt{p/B}$ holomorphic and $p_2=Bp_1$. Both are continuous
up to the line, decay at least as $|z|^{-1}$ and satisfy
$\|p_i\|_{L^2(\mathbb R)}^2=\|p\|_{L^1(\mathbb R)}$.
For $q=p_1,p_2$ we use
\begin{equation}\label{eq:gaugeembedding}
 4\int_{\mathbb H}y|q'|^2\,dA=\int_{\mathbb R}|q|^2,\qquad
 \int_{\mathbb H}|q|^2\,d\mu\le
 C\|\mu\|_{\rm CM}\int_{\mathbb R}|q|^2 .
\end{equation}
Indeed, integrate $\Delta |q|^2=4|q'|^2$ against
$(y-\delta)_+$ and let $\delta\downarrow0$.
The terms at infinity vanish by the decay and $q'=O(|z|^{-2})$.
For the second estimate, $q$ is the Poisson integral of its trace
by the maximum principle. Its maximal function
$q^*(s)=\sup_{|x-s|<y}|q(x+iy)|$ is bounded by $C\mathcal M |q|(s)$,
where $\mathcal M$ is the centered interval maximal operator.
This follows by splitting the Poisson kernel into intervals of
radii $2^n y$ about $s$, $n\ge 1$, with weights $O(2^{-n})$.
For completeness, selecting disjoint intervals of decreasing
length from a finite cover of any compact subset of
$\{\mathcal M b>t\}$ by intervals with average of $|b|$ above $t$
gives a cover by their triples. Thus
$|\{\mathcal M b>t\}|\le (6/t)\int_{|b|>t/2}|b|$.
Integration against $2t\,dt$ proves the $L^2$ bound.
The set $\{|q(z)|>t\}$ lies in the union of the boxes over the
components of $\{q^*>t\}$, since $(x-y,x+y)$ belongs to this open
set whenever $|q(x+iy)|>t$. Another integration in $t$ proves
\eqref{eq:gaugeembedding}.

The term $g$ in \eqref{eq:gaugetest} is now controlled by applying
\eqref{eq:gaugeembedding} to both factors with $d\mu=|g|\,dA$.
For the other terms we use
\[
 \int p\operatorname{div} V\,dA=-\int (V_1+iV_2)p'\,dA,
 \qquad
 \int W b\,dA=2i\int y(\bar\partial W)b\,dA
\]
when $W$ is compactly supported and $W\bar\partial b=0$.
The second formula follows from $\bar\partial y=i/2$.
Apply it first to $W=V_1+iV_2$, $b=p'$, then to $W=U_j$,
$b=a_j p$. For example, the resulting integrals are bounded
using
\begin{align*}
 \int y|\nabla V|\,|p_1' p_2|\,dA
 &\le \left(\int y|p_1'|^2\,dA\right)^{1/2}
       \left(\int y|\nabla V|^2|p_2|^2\,dA\right)^{1/2},\\
 \int y|\nabla U_j|\,|a_j p|\,dA
 &\le \left(\int y|\nabla U_j|^2|p_1|^2\,dA\right)^{1/2}
       \left(\int y|a_j|^2|p_2|^2\,dA\right)^{1/2}.
\end{align*}
This proves \eqref{eq:gaugetest}.

\smallskip\noindent\textbf{Bound in the half-plane.}
Let $h_0(z)=\pi^{-1}\int f(w)/(z-w)\,dA(w)$, so that
$\bar\partial h_0=f$. Cauchy's formula gives
$\int_{\mathbb R}p h_0=2i\int_{\mathbb H}p f\,dA$.
By \eqref{eq:gaugetest}, Hahn--Banach and $L^1$ duality,
there is a function $b$ on the line with $\|b\|_\infty\le C$ and
$\int_{\mathbb R}p(b-h_0)=0$ for every such $p$.
Denote Poisson extension by $P$. The function
$P[b-h_0]$ is holomorphic, since differentiation of its kernel by
$\bar\partial_z$ gives a constant times $(s-\bar z)^{-2}$,
an admissible test. Consequently
\[
 h=h_0+P[b-h_0],\qquad \bar\partial h=f,\qquad
 h(z)-P[b](z)=\int_{\mathbb H} R(z,w) f(w)\,dA(w),
\]
where
\[
 R(z,w)=\frac1\pi\left(\frac1{z-w}-\frac1{\bar z-w}\right).
\]
Indeed, for $w\in\mathbb H$ the Poisson extension of
$(s-w)^{-1}$ is $(\bar z-w)^{-1}$.

Fix $z=x+iy$ and write $w=\xi+i\eta$. Take a smooth cutoff $\chi$
vanishing on $B_{y/4}(z)$ and equal to one off $B_{y/2}(z)$, with
$|\nabla\chi|\le C/y$. The integral with factor $1-\chi$ is
bounded since $|f(w)|\le C/y$ there. On each remaining shell
$r\le |w-z|\le 2r$, $r=2^n y/4$, $n\ge0$, we have
\[
 |R|\le Cy/r^2,\qquad |\nabla_w R|\le Cy/r^3.
\]
The shell lies in a box of length $Cr$. The term with $g$ costs
$O(y/r)$ per shell. The same holds for the divergence term after
integration by parts against $\chi R$. Finally,
\[
  \int \chi R U_j a_j\,dA(w)
   =2i\int \eta R\bar\partial_w(\chi U_j)a_j\,dA(w),
\]
because $R$ is holomorphic in $w$ away from the pole.
On each shell $\int \eta|\nabla(\chi U_j)|^2\,dA
\le C r\|U_j\|_X^2$, including the cutoff region.
Cauchy--Schwarz thus bounds this contribution by
$C(y/r)\|U_j\|_X\|a_j\|_Y$ per shell.
Summation gives $\|h\|_\infty\le C$.

\smallskip\noindent\textbf{Carleson energy.}
Eliminate the normal derivative in the divergence by setting
\[
 H=h+2iV_2,\qquad
 B_0=\bar\partial H=\partial_x W+\sum_j U_j a_j+g,\qquad
 W=V_1+iV_2 .
\]
Then $\|H\|_\infty+\|B_0\|_Y\le C$. For $\ell=|I|$ take a real
smooth cutoff $0\le\chi\le1$ equal to one on $T(I)$, supported
in the doubled box up to the line and satisfying
$|\nabla^j\chi|\le C\ell^{-j}$ for $j=1,2$.
Write $t=(y-\delta)_+$ for $0<\delta<\ell$ and
$E=\int t\chi^2|\nabla H|^2\,dA$.
Testing
\[
 \Delta |H|^2=2|\nabla H|^2+
      8\operatorname{Re}(\overline H\partial B_0)
\]
against $t\chi^2$ and integrating by parts gives
\begin{equation}\label{eq:gaugeenergy}
 E\le C\ell+C\sqrt{\ell E}
    + C\left|\int_{y>\delta} A B_0\,dA\right|,
 \qquad A=\chi^2\overline H .
\end{equation}
Indeed, the total variation of $\Delta(t\chi^2)$ is $O(\ell)$,
including its mass on $y=\delta$. In the term with $\partial B_0$,
differentiating $t$ produces the last integral. Differentiating $A$
costs at most $C\sqrt{\ell(E+\ell)}$ by
$\int_{T(2I)}t|B_0|^2\,dA\le C\ell$ and
$\int t|\nabla A|^2\,dA\le C(E+\ell)$.

The last integral in \eqref{eq:gaugeenergy} has a direct $O(\ell)$
bound for the $g$ part. For the other parts use the identities
\begin{align*}
 \int_{y>\delta} A\partial_x W\,dA
   &=\int t\big(\partial_x A\,\partial_y W-
                     \partial_y A\,\partial_x W\big)\,dA,\\
 \int_{y>\delta} A U_j a_j\,dA
   &=2i\int t\bar\partial(A U_j)a_j\,dA .
\end{align*}
In the first identity one integrates $\partial_y t$ by parts
and then transfers $\partial_x$ off $\partial_y W$.
The second uses $U_j\bar\partial a_j=0$.
Cauchy--Schwarz with the same bound on $\nabla A$ controls their
sum by $C\sqrt{\ell(E+\ell)}$. Absorption yields $E\le C\ell$.
Letting $\delta\downarrow0$ and subtracting $2iV_2$ gives
$\|y|\nabla h|^2\,dA\|_{\rm CM}\le C$.

\smallskip\noindent\textbf{Interior regularity and passage to the limit.}
After dilation the equation is $\bar\partial W_z h=y W_z f$.
The right side is uniformly bounded in $C^{1,{\beta_*}}(B_{1/2})$
by a finite covering with smaller disks at comparable heights.
Thus $\|W_z h\|_{C^{2,{\beta_*}}(B_{1/4})}\le C_{\beta_*}$.
Here is a direct justification of the interior estimate.
Multiply the dilated right side by a smooth cutoff supported in
$B_{1/2}$ and equal to one on $B_{3/8}$, and take its Cauchy
transform. The difference from $W_z h$ is bounded and holomorphic
on $B_{3/8}$. For the transform, move one derivative onto the
compactly supported datum. The remaining $\bar\partial$ derivative
recovers that datum's derivative and the $\partial$ derivative
has principal value kernel $-1/(\pi z^2)$, by integration by parts
outside a shrinking disk. This kernel has mean zero on circles.
For a $C^{\beta_*}$ function $b$ supported in $B_{1/2}$, subtract
$b(v)$ near the kernel center $v$ to bound its integral by
$C_{\beta_*}\|b\|_{C^{\beta_*}}$. To compare centers $v,v'$ at distance
$d<1/8$, subtract the same constant $b(v)$ in both integrals,
using concentric truncations at infinity. On $B_{2d}(v)$ the
first integral costs $O(d^{\beta_*})$ for unit norm. For the second,
subtract $b(v')$ there and use cancellation on $B_d(v')$ for
the constant difference, with the same cost. Off $B_{2d}(v)$
the difference of the kernels costs at most
$C d\int_{2d}^\infty r^{{\beta_*}-2}\,dr=O_{\beta_*}(d^{\beta_*})$.
The discrepancy of the outer truncations vanishes at infinity.
These estimates give the asserted regularity, first by smoothing
the data if necessary.

For general inputs let $\chi_n$ be a product of a radial cutoff
equal to one on $B_n(0)$, zero off $B_{2n}(0)$, and a vertical
cutoff vanishing for $y<1/n$ and equal to one for $y>2/n$.
Use fixed smooth profiles at the indicated scales. The scaled
derivatives are uniformly bounded to every fixed order. Moreover
$|\nabla\chi_n|\,dA$ is uniformly Carleson, since its density is
bounded by
$C n\,\mathbf{1}_{\{1/n<y<2/n\}}+
 C n^{-1}\mathbf{1}_{\{y<2n\}}$.
Hence $\|\chi_n\|_X+\|\nabla\chi_n\|_Z\le C$.
Write
\[
 \chi_n f=\operatorname{div}(\chi_n V)+
  \sum_j (\chi_n U_j)a_j+\chi_n g-\nabla\chi_n\cdot V.
\]
The estimates above apply uniformly. Local compactness in $C^2$,
followed by lower semicontinuity of the H\"older seminorms and
Fatou's lemma in each box, finishes the proof.
\end{proof}

\end{document}